%% file: main.tex
\documentclass[11pt,a4paper]{article}
\usepackage[T1]{fontenc}
\usepackage[utf8]{inputenc}
\DeclareUnicodeCharacter{0229}{\k{e}}
\usepackage{lmodern}
\usepackage{microtype}
\usepackage{geometry}
\usepackage{amsmath,amssymb,amsthm,mathtools,mathrsfs}
\usepackage{graphicx,csquotes}
\usepackage[mathcal]{euscript}
\usepackage[english]{babel}
\usepackage{url}
\usepackage{enumitem}
\usepackage{tocloft}
\usepackage{xcolor}
\usepackage[backend=biber,style=alphabetic,sorting=nyt,maxbibnames=99,doi=false,url=false,isbn=false,eprint=true]{biblatex}
\DeclareFieldFormat[article,inbook,incollection,inproceedings]{title}{#1}
\AtBeginBibliography{\small}
\usepackage{hyperref}
\usepackage{fancyhdr}
\hypersetup{colorlinks=true,linkcolor=blue,citecolor=blue,urlcolor=blue,filecolor=blue,menucolor=blue,pdfauthor={},pdftitle={Arithmetic Purity of Strong Approximation for Certain del Pezzo Varieties}}
\setlist[enumerate]{leftmargin=2em,itemsep=0.25em,topsep=0.4em}
\numberwithin{equation}{section}
\input{macros}

\title{\textbf{Arithmetic Purity of Strong Approximation for Certain del Pezzo Varieties}\\[0.4em]}
\author{Chen Zhang}
\date{}
\begin{document}
\maketitle
\begin{abstract}
Over a number field $k$, we prove that weak approximation with Brauer--Manin obstruction implies arithmetic purity of strong approximation with Brauer--Manin obstruction for del Pezzo surfaces of degrees $2$, $3$, and $4$ and for smooth cubic hypersurfaces. The proof uses two basic tools, the anchoring lemma and the escaping lemma, which we introduce to establish arithmetic purity for varieties with abundant $k$-rational curves.
\end{abstract}
{\small\tableofcontents}
\input{01_introduction.tex}
\input{02_preliminaries.tex}
\input{03_anchor_escape.tex}
\input{04_degree_four_del_pezzo_surfaces.tex}
\input{05_cubic_hypersurfaces.tex}
\input{06_degree_two_del_pezzo_surfaces.tex}
\clearpage

\printbibliography[heading=bibintoc,title={References}]
\bigskip
\begin{flushleft}
\small
\textsc{School of Mathematical Sciences, Capital Normal University,
105 Xisanhuanbeilu, 100048 Beijing, China}\\[0.3em]
\textit{E-mail address: }
\href{mailto:chenzhangwtp@gmail.com}
{\texttt{chenzhangwtp@gmail.com}}
\end{flushleft}

\end{document}

%% file: macros.tex
\newcommand{\Z}{\mathbb{Z}}

\newcommand{\ZZ}{\mathcal{Z}}
\newcommand{\Q}{\mathbb{Q}}

\renewcommand{\P}{\mathbb{P}}

\renewcommand{\O}{\mathcal{O}}

\newcommand{\I}{\mathcal{I}}

\newcommand{\T}{\mathcal{T}}

\newcommand{\ol}{\overline}
\newcommand{\sm}{\mathrm{sm}}

\newcommand{\A}{\mathbf{A}}

\newcommand{\U}{\mathcal{U}}
\newcommand{\M}{\mathcal{M}}

\newcommand{\E}{\mathcal{E}}

\newcommand{\Pic}{\operatorname{Pic}}

\newcommand{\codim}{\operatorname{codim}}

\newcommand{\charf}{\operatorname{char}}
\newcommand{\Spec}{\operatorname{Spec}}

\newcommand{\pr}{\operatorname{pr}}

\DeclareMathOperator{\ev}{ev}

\newtheorem{thm}{Theorem}[section]

\newtheorem{cor}[thm]{Corollary}

\newtheorem{prop}[thm]{Proposition}
\newtheorem{lem}[thm]{Lemma}

\newtheorem{quest}[thm]{Question}

\theoremstyle{definition}
\newtheorem{defn}[thm]{Definition}

\theoremstyle{remark}
\newtheorem{rem}[thm]{Remark}

\newcommand{\XX}{\mathcal{X}}
\newcommand{\Br}{\operatorname{Br}}
\newcommand{\Brnr}{\operatorname{Br}_{\mathrm{nr}}}
\newcommand{\WA}{\operatorname{WA}}
\newcommand{\APSA}{\operatorname{APSA}}
\newcommand{\SA}{\operatorname{SA}}
\newcommand{\Bl}{\operatorname{Bl}}
\newcommand{\rk}{\operatorname{rank}}
\newcommand{\inv}{\operatorname{inv}}

\newcommand{\Anc}{\operatorname{Anc}}
\newcommand{\evz}{\operatorname{ev}_0}
\newcommand{\Fv}{\mathbb F_v}

\newcommand{\Sm}{\operatorname{Sm}}

%% file: 01_introduction.tex
\section{Introduction}\label{introduction}

\subsection{Arithmetic Purity}
Let $k$ be a number field and $\Omega$ its set of places. Unlike weak approximation, strong approximation is not a birational invariant of smooth varieties. Inspired by various purity results in geometry, Wittenberg formulated the following question.
\begin{quest}\cite[Question~2.11]{Wittenberg2018Purity}
\label{wittenberg-purity}
Let $S\subset\Omega$ be a finite subset. Let $X$ be a smooth and separated variety which satisfies strong approximation off $S$. If $Z\subset X$ denotes a closed subset of codimension at least $2$, does $X\setminus Z$ satisfy strong approximation off $S$?
\end{quest}
Cao, Liang and Xu subsequently formulated a Brauer--Manin version of this question.
\begin{quest}\cite[Question~1.2]{CaoLiangXu2019}
\label{brauer-manin-purity}
Let $X$ be a smooth geometrically integral variety over a number field $k$ and $S$ be a finite set of places of $k$. Suppose that $\Pic(X_{\bar{k}})$ is finitely generated and $\bar{k}[X]^\times=\bar{k}^\times$ where $\bar{k}$ is an algebraic closure of $k$. If $X$ satisfies strong approximation with Brauer--Manin obstruction off $S$, does any open sub-variety of $X$ with complement of codimension $\geq 2$ satisfy the same property?
\end{quest}
We say that $X$ satisfies arithmetic purity of strong approximation (with Brauer--Manin obstruction) off $S$ if every open subvariety of $X$ with complement of codimension at least two satisfies strong approximation (with Brauer--Manin obstruction) off $S$. When $S=\varnothing$, we simply omit ``off $S$''.

Early instances of arithmetic purity were obtained by Wei and, independently, Cao and Xu, who established the property for affine spaces off any place \cite{WeiToric2021,CaoXuToric2018}. Substantial progress was subsequently made for linear algebraic groups and their homogeneous spaces, notably in the work of Cao, Liang and Xu \cite{CaoLiangXu2019} and Cao and Huang \cite{CaoHuang2020}. For toric varieties, the work of Wei \cite{WeiToric2021} was complemented by Chen's result on smooth complete toric varieties, which allows approximation at all places \cite{Chen2024}. Wei, Xu and Zhu established arithmetic purity for certain affine intersections of two quadrics \cite[Theorem~1.6]{WeiXuZhu2025} and for del Pezzo surfaces of degree at least five \cite[Proposition~8.11]{WeiXuZhu2024}.

In the author's earlier work \cite{zhang2026arithmeticpuritystrongapproximation}, we studied arithmetic purity using $k$-rational curves on complete intersections of large dimension, with a connecting lemma that requires suitable pairs of $k$-rational points to be connected by a $k$-rational curve. As a continuation, we propose an \emph{anchoring lemma}~\ref{anchor} in this paper. Roughly speaking, an abundance of $k$-rational curves passing through each sufficiently general $k$-point can upgrade weak approximation to strong approximation which is compatible with the Brauer--Manin obstruction. The \emph{escaping lemma}~\ref{escape}, which is essentially a combination of a uniform Lang--Weil estimate with Hensel lifting, is used to verify the local lifting condition in the anchoring lemma. 

In this paper, we apply the anchoring and escaping lemmas to verify arithmetic purity with Brauer-Manin obstruction for del Pezzo surfaces of degrees $2,3,4$ and for cubic hypersurfaces, using the theory of $k$-rational curves on these varieties as explained later. 

\begin{thm}
    Let $X$ be a del Pezzo surface of degree $2$, $3$, or $4$ over a number field $k$. If $X$ satisfies weak approximation with Brauer--Manin obstruction, then $X$ satisfies arithmetic purity of strong approximation with Brauer--Manin obstruction.
\end{thm}

\begin{thm}
    Let $X$ be a smooth cubic hypersurface over a number field $k$. If $X$ satisfies weak approximation with Brauer--Manin obstruction, then $X$ satisfies arithmetic purity of strong approximation with Brauer--Manin obstruction.
\end{thm}

The del Pezzo surface cases follow from Theorems~\ref{dp4-purity}, \ref{cubic-purity}, and~\ref{dp2-purity}, or from the degree-two case via Theorem~\ref{del-pezzo-purity}. Theorem~\ref{cubic-purity} proves the cubic hypersurface statement.

The well-known conjecture of Colliot-Th\'el\`ene \cite{ColliotThelene2003}, which remains open, predicts weak approximation with Brauer-Manin obstruction for del Pezzo surfaces and smooth cubic hypersurfaces of dimension at least two, since these are Fano varieties. For degree-four del Pezzo surfaces with a rational point, Salberger and Skorobogatov proved weak approximation with Brauer--Manin obstruction \cite{SalbergerSkorobogatov1991}. For smooth cubic surfaces with a rational point, Swinnerton-Dyer proved weak weak approximation \cite{SwinnertonDyer2001}. For a degree-two del Pezzo surface, Demeio, Streeter and Winter proved weak weak approximation assuming a very general rational point \cite{DemeioStreeterWinter2024}. For smooth cubic hypersurfaces, Skinner proved weak approximation over number fields in dimension at least $15$ \cite{Skinner1997}. Tian and Zhang lowered the bound to $10$ over totally imaginary number fields \cite{TianZhang2018}.

In the degree-two and degree-three cases above, our argument gives arithmetic purity of strong approximation off the same finite set of places as in the corresponding weak weak approximation result (Remark~\ref{anchor-off-s}).

\subsection{Rational curves on del Pezzo surfaces}

An essential condition for applying the anchor-escape framework is that a general rational point on $X$ should lie on a family of $k$-rational curves. We describe the families of $k$-rational curves through a fixed general point on del Pezzo surfaces of degrees $2$, $3$, and $4$. For higher-dimensional analogues of these examples, such curves can be obtained by taking suitable linear sections.

\medskip
\noindent\textbf{1. Quartic del Pezzo surface.} Let $X$ be a quartic del Pezzo surface with $x\in X(k)$. Consider the anticanonical quartic through $x$,
\[
C_{x,y}=\langle T_yX,x\rangle\cap X
\]
of arithmetic genus $1$, singular at $y\in X(k)$ and hence $k$-rational when $x$ and $y$ are general. The normalization of $C_{x,y}$ induces a family of $k$-rational curves through $x$ as $y$ moves on $X$.

\medskip
\noindent\textbf{2. Cubic surface.} Let $X$ be a smooth cubic surface with $x\in X(k)$. The tangent construction of $k$-rational curves and the secant involution come from the classical work of Segre and Manin \cite{Segre1943,ManinCubic1986}. Let $x\in X(k)$ be a general point. Consider the anticanonical cubic through $x$
\[
C_x= T_xX\cap X
\]
of arithmetic genus $1$, singular at $x$ and hence $k$-rational. Consider the secant involution
\[
\tau_x: X \dashrightarrow X, \qquad x'\mapsto (\langle x,x'\rangle\cap X)-x-x'
\]
associating $x'$ to the residual point of $\langle x,x'\rangle\cap X$. For $y\in C_x(k)\setminus \{x\}$, the curve $C_y$ meets $C_x$ in $C_x\cap C_y= (T_xX\cap T_y X)\cdot X=2y+r$ for a smooth point $r\in C_x(k)\cap C_y(k)\setminus\{x,y\}$ when $x$ and $y$ are general. Composing the normalization $\nu_y: \P^1_k \to C_y$ with the secant involution $\tau_x$ produces
\[
f_{x,y}=\tau_x \circ \nu_y: \P^1_k \longrightarrow X,\quad \nu_y^{-1}(r) \mapsto x,
\]
($\tau_x(r)=x$ since $r\in C_x\setminus\{x\}$), which is a family of $k$-rational curves through $x$ as $y$ moves on $C_x$.

\smallskip
\noindent\textbf{3. Degree-two del Pezzo surface.} Let $X$ be a degree-two del Pezzo surface, with anticanonical double cover $\kappa:X\to\P^2_k$ and deck involution $\iota$. Following \cite{DemeioStreeterWinter2024}, choose a general point $p_0\in X(k)$ and the rational seed
\[
C_{p_0}\in |-2K_X|,
\]
containing $p_0$ with multiplicity $3$. Let $c:\P^1_k\to C_{p_0}$ be its normalization. On a suitable open subset of $X\times X$, define
\[
\phi:X\times X \dashrightarrow X,\qquad (p,q)\mapsto 2\iota(p)-q
\] 
using the group law on the genus $1$ curve $E_{p,q}=\kappa^{-1}(\langle\kappa(p),\kappa(q)\rangle)$ (independent of the choice of group structure).

For a general anchor $x\in X(k)$, choose $a\in\P^1(k)$ and set
\[
f_{x,a}:\P^1_k \to X,\qquad  t\mapsto \phi\bigl(c(t),\phi(c(a),x)\bigr),
\]
with $f_{x,a}(a)=x$ by the involution property. This provides a family of $k$-rational curves through $x$ as $a$ moves on $\P^1$.

\paragraph{Acknowledgements.} The author is grateful to Professor Fei Xu for helpful discussions, during which the idea of using a \emph{single} anchor point in the anchoring lemma emerged.

As a first test of the rational-curve approach in low dimension, the author sought to prove arithmetic purity for degree-four del Pezzo surfaces using tangent quartics and realized that a uniform Lang--Weil estimate could supplement the anchoring lemma. Through discussions with GPT, the author confirmed that this approach was viable. Later in the project, the escaping lemma was developed and refined through further discussions between the author and GPT. GPT also supplied classical geometric arguments from earlier work on del Pezzo varieties. Some of these arguments informed the proof strategies and were incorporated into preliminary drafts.

The author organized and wrote the final manuscript, reviewed the mathematical arguments, and takes full responsibility for its content.

%% file: 02_preliminaries.tex
\section{Preliminaries}\label{preliminaries}

\subsection{Conventions}\label{conventions}
Let $k$ be a number field, $\Omega_k$ its set of places, and $\A_k$ its ring of adeles. Unless otherwise specified, all approximation statements use all places. Let $X/k$ be a smooth geometrically integral variety. We denote by $X(k_\Omega)$ the product space of $X(k_v)$ for $v\in \Omega_k$. We say $X$ satisfies arithmetic purity of strong approximation ($\APSA$) if $X\setminus Z$ satisfies strong approximation for every closed $Z\subset X$ with $\codim_X Z\ge 2$.

To describe weak approximation with Brauer--Manin obstruction for a non-proper variety, we introduce the unramified Brauer group, in the sense of \cite[\S 6]{HarariSzamuely2008} and \cite[Chapter 6]{ColliotSkorobogatov2021}. We define $\Brnr(X)=\Brnr(k(X)/k)$. If $X$ admits a smooth proper compactification $\overline{X}$, then $\Brnr(X)$ is canonically isomorphic to $\Br(\overline{X})$. We write $\Br_0(X)=\operatorname{im}(\Br(k)\to\Br(X))$.

For an unramified class $\alpha$, evaluation is trivial at all but finitely many places, uniformly on the local variety. Hence the sum
\[
\sum_{v\in\Omega_k}\inv_v\alpha(u_v)\in\Q/\Z, \qquad (u_v)_v\in\prod_{v\in\Omega_k}X(k_v),
\]
is defined. We say $X$ satisfies weak approximation with unramified Brauer--Manin obstruction ($\WA$--BM) if the closure of $X(k)$ in the product space (with product topology) is exactly the orthogonal subset
\[
X(k_\Omega)^{\Brnr}=\left\{(u_v)_v\in X(k_\Omega) \mid \sum_v\inv_v\alpha(u_v)=0\quad\forall\alpha\in\Brnr(X)\right\}.
\]
Strong approximation with Brauer--Manin obstruction ($\SA$--BM) means
\[
\ol{X(k)}^{\,X(\A_k)}=X(\A_k)^{\Br(X)}.
\]
We say $X$ satisfies arithmetic purity of strong approximation with Brauer--Manin obstruction ($\APSA_{\mathrm{BM}}$) if, for every $U=X\setminus Z$ with closed $Z\subset X$ of codimension at least two, $U$ satisfies strong approximation with Brauer--Manin obstruction. If $X$ has ordinary strong approximation, then $X(\A_k)^{\Br(X)}=X(\A_k)$; purity of the Brauer group below shows that in this situation $\APSA_{\mathrm{BM}}$ is equivalent to ordinary $\APSA$.

If $U=X\setminus Z$ with $\codim_X Z\ge 2$, the purity theorem \cite[Corollary 6.8.5]{Poonen2017} gives $\Br(U)=\Br(X)$. In particular, if $X$ is proper, then $\Br(U)=\Brnr(U)$.

\subsection{Brauer--Manin tools}\label{brauer-manin-tools}
We collect some tools for approximation with Brauer--Manin obstruction.
\begin{lem}\label{wa-bm-open}
Suppose a smooth geometrically integral $X/k$ satisfies $\WA$--BM in the product topology. For any dense open subset $V\subset X$, the set $V(k)$ is dense in $X(k_\Omega)^{\Brnr}$ with product topology. In particular $V$ satisfies $\WA$--BM for its own unramified Brauer group.
\end{lem}
\begin{proof}
    Let $W=\prod_{v\in S} W_v\times \prod_{v\notin S} X(k_v)$ be a basic open subset of $X(k_\Omega)$ meeting $X(k_\Omega)^{\Brnr}$. Let $(x_v)_v$ be a tuple of local points in $W\cap X(k_\Omega)^{\Brnr}$. Choose an archimedean place $w$. Then $V(k_w)$ is open and dense in $X(k_w)$. The evaluations of Brauer classes are constant on connected components at real places and vanish identically at complex places \cite[Proposition 8.2.9]{Poonen2017}. We may intersect $W_w$ (or $X(k_w)$ if $w\notin S$) with $V(k_w)$, obtaining a local point $y_w$ with the same evaluations as $x_w$ for every Brauer class.

    After this shrinking at $w$, the open subset $W$ still contains a tuple of local points orthogonal to $\Brnr(X)$. The $\WA$--BM property of $X$ yields a rational point $x\in X(k)$ with $x\in V(k_w)$, therefore in $V(k)$. Birational invariance of the unramified Brauer group identifies $\Brnr(X)$ with $\Brnr(V)$, giving the final assertion.
\end{proof}

\begin{lem}\label{brauer-moving}
Let $k$ be a number field and let $X/k$ be a smooth geometrically integral variety with $X(k)\neq\varnothing$. Assume that
\[
\Br(X)=\Brnr(X), \qquad \Br(X)/\Br_0(X)\text{ is finite}.
\]
Then there exists a finite set $S_B\subset\Omega_k$ such that the following statements hold.

(i) For every place $v\notin S_B$, every $\alpha\in\Br(X)$, and all $x,y\in X(k_v)$, one has
\[
\inv_v\alpha(x)=\inv_v\alpha(y).
\]

(ii) Suppose moreover that $X$ satisfies $\WA$--BM. Let $G\subset X$ be a nonempty Zariski-open subset, let $S\subset\Omega_k\setminus S_B$ be finite, and let $L_v\subset X(k_v)$ be a nonempty analytic open subset for each $v\in S$. Then there exists a $k$-point
\[
y\in G(k)\cap \prod_{v\in S}L_v.
\]
\end{lem}

\begin{proof}
Choose representatives $\alpha_1,\ldots,\alpha_r$ of the finite quotient $\Br(X)/\Br_0(X)$. Since each Brauer class $\alpha_i$ is unramified by assumption, its evaluation vanishes identically outside a finite set $S_i\subset \Omega_k$. Let $S_B$ be the union of such $S_i$. Then every class $\alpha_i$ has trivial evaluation outside $S_B$. Meanwhile, classes in $\Br_0(X)$ have point-independent evaluations. This proves (i).

Choose a sufficiently large finite place $w\notin S\cup S_B$. Since $X(k)\neq\varnothing$, $X$ is smooth and geometrically integral, and $G$ is a nonempty Zariski-open subset, the set $L_w=G(k_w)$ is open and nonempty.

Take a point $x\in X(k)$, which belongs to the Brauer--Manin set $X(\A_k)^{\Br(X)}$. Replace $x_w$ by an arbitrary point $t_w\in L_w$ and replace $x_v$ by some $t_v\in L_v$ for each $v\in S$. By (i) and the assumption that $S\subset \Omega_k\setminus S_B$, the resulting tuple remains orthogonal to $\Br(X)$. The $\WA$--BM hypothesis now yields a rational point $y\in X(k)$ such that $y\in L_w$ and $y\in L_v$ for every $v\in S$. The condition at $w$ implies $y\in G(k)$.
\end{proof}

\begin{lem}\label{blow-up-descent}
Let $X$ be a smooth proper geometrically integral surface over a number field $k$.

(i) Let $Z\subset X$ be a closed subset and let $p\in (X\setminus Z)(k)$. Write $\pi:Y=\Bl_p X\to X$ for the blow-up at $p$. If $Y\setminus\pi^{-1}(Z)$ satisfies $\SA$--BM, then so does $X\setminus Z$.

(ii) Suppose that $X$ satisfies $\WA$--BM. If $\Br(X)/\Br_0(X)$ is finite, then $\Bl_p X$ satisfies $\WA$--BM for every $p\in X(k)$. If there is a dense open subset $X^\circ\subset X$ such that $\Bl_p X$ satisfies $\APSA_{\mathrm{BM}}$ for every $p\in X^\circ(k)$, then $X$ satisfies $\APSA_{\mathrm{BM}}$.
\end{lem}

\begin{proof}
For (i), put $U=X\setminus Z$ and $V=\pi^{-1}(U)$. Let $E$ be the exceptional curve of $Y=\Bl_p X$. The map $\Br(U)\to\Br(V)$ is an isomorphism since $\Br(V)$ injects into $\Br(V\setminus E)\cong \Br(U\setminus\{p\})$ and the composite $\Br(U)\to\Br(U\setminus\{p\})$ is an isomorphism by purity.

The map $V(k_v)\to U(k_v)$ is surjective at every place $v$ because the fiber over $p$ is $\P^1_k$ and $\pi$ is an isomorphism elsewhere. The morphism $V\to U$ extends to a proper morphism of integral models outside a finite set of places, so local lifts of integral points are integral at each such place by the valuative criterion for properness. This gives surjectivity on adelic points. The pullback isomorphism on Brauer groups then gives a continuous surjection $V(\A_k)^{\Br(V)}\to U(\A_k)^{\Br(U)}$, so $\SA$--BM on $V$ implies $\SA$--BM on $U$.

For the first assertion of (ii), let $E$ be the exceptional curve of $Y=\Bl_p X$. Since $\Br(Y)/\Br_0(Y)$ is finite by birational invariance, analytic density of $(Y\setminus E)(k_v)$ and local constancy of Brauer evaluations \cite[Proposition~8.2.9(a)]{Poonen2017} allow us to move any point of $Y(\A_k)^{\Br(Y)}$ off $E$ at the finitely many places under consideration, while staying in the Brauer--Manin set. 
By Lemma~\ref{wa-bm-open}, we approximate its image in $X(\A_k)^{\Br(X)}$ by points of $(X\setminus\{p\})(k)$ whose lifts give the required approximation on $Y$.

For the second assertion of (ii), let $Z\subset X$ be closed of codimension at least two and put $U=X\setminus Z$. We may assume $U(\A_k)^{\Br(U)}\neq\varnothing$, so $X(\A_k)^{\Br(X)}\neq\varnothing$ by functoriality. Lemma~\ref{wa-bm-open} therefore gives a point $p\in (X^\circ\setminus Z)(k)$.

The blow-up $\pi:Y=\Bl_p X\to X$ is an isomorphism over $X\setminus\{p\}$, so $\pi^{-1}(Z)$ has codimension at least two in $Y$. The $\APSA_{\mathrm{BM}}$ property of $Y$ and (i) give $\SA$--BM on $U$.
\end{proof}

%% file: 03_anchor_escape.tex
\section{Anchor-Escape}\label{anchor-escape}

In this section, we introduce two basic tools of our approach, the anchoring lemma and the escaping lemma. The anchoring lemma is used to verify arithmetic purity assuming weak approximation with Brauer--Manin obstruction, using $k$-rational curves on the variety $X$. As the anchoring lemma requires lifting points with integral evaluations to the curve at large primes, we introduce an escaping lemma to verify this condition under suitable geometric assumptions on the family of anchored curves.

\subsection{Anchoring lemma}

\begin{lem}[Anchoring lemma]\label{anchor}
Let $U/k$ be smooth and geometrically integral, assume that $U$ satisfies $\WA$--BM, and choose a dense open subset $V\subset U$. Fix an integral model $\U$ outside a finite set $S_{a}$ containing the archimedean places. Suppose that for every $x\in V(k)$ and every finite set $S$ of finite places outside $S_{a}$, there exist a $k$-morphism and a marked point
\[
f\colon\P^1_k\longrightarrow U,\qquad a\in\P^1(k),\qquad f(a)=x,
\]
such that, for each $v\in S$, there exists a point $b_v\in\P^1(k_v)$ satisfying $f(b_v)\in\U(\O_v)$. Then $U$ satisfies $\SA$--BM, i.e.
\[
\ol{U(k)}^{\,U(\A_k)}=U(\A_k)^{\Br(U)}.
\]
\end{lem}
\begin{proof}
Let $W$ be a basic adelic neighbourhood meeting $U(\A_k)^{\Br(U)}$,
\[
W=\prod_{v\in T} W_v\times\prod_{v\notin T}\U(\O_v), \quad T\supset S_a.
\]
A point of $W$ orthogonal to $\Br(U)$ is orthogonal to $\Brnr(U)$. By Lemma~\ref{wa-bm-open} and $\WA$--BM on $U$, choose $x\in V(k)$ lying in $W_v$ at every $v\in T$. The set
\[
S(x)=\{v\notin T \mid x\notin\U(\O_v)\}
\]
is finite. Apply the hypothesis to $x$ and $S(x)$, obtaining $f$, $a$, and $b_v$ with integral evaluations.

Spread out $f$ to a morphism over $\O_{T'}$ for some $T'\supseteq T\cup S(x)$. The following open subset
\[
 \prod_{v\in T} f^{-1}(W_v) \times \prod_{v\in S(x)} f^{-1} (\U(\O_v)) \times\prod_{v\in T'\setminus (S(x)\cup T)}f^{-1}(\U(\O_v)) \times \prod_{v \notin T'} \P^1(\O_v)
\]
is nonempty by our assumption for the morphism $f$. By strong approximation on $\P^1$, choose a rational point $c\in\P^1(k)$ in the open subset above. Then $f(c)\in U(k)$ lies in $W$.
\end{proof}

\begin{rem}\label{anchor-off-s}
The anchoring lemma~\ref{anchor} above can also upgrade weak approximation on $U$ off $S$ to strong approximation off the same $S$ for a finite set $S$ of places, under the same hypothesis of pointed rational curves.
\end{rem}

\subsection{Escaping lemma}

The following proposition is a classical application of the Lang--Weil--Nisnevich estimate. See the proof of \cite[Lemma~2.10]{DemeioStreeterWinter2024} for a detailed proof. Recall that we say a scheme $X$ of finite type over a field $k$ is split if it contains a nonempty geometrically integral open subscheme.

\begin{prop}\label{split-fiber-surjectivity}
Let $k$ be a number field, let $T$ be a reduced $k$-scheme of finite type, and let $f:Y\to T$ be a morphism of finite type. Suppose that every scheme-theoretic fiber $Y_t$ for $t\in |T|$ is split over $\kappa(t)$.

Then there exist a finite set $S$ of places and models $\mathcal Y\to\mathcal T$ over $\O_{k,S}$ such that, for every finite place $v\notin S$, the map
\[
\mathcal Y(\Fv)\longrightarrow\mathcal T(\Fv)
\]
is surjective.
\end{prop}

The following escaping lemma is used to verify the local lifting condition in the anchoring lemma~\ref{anchor}. In the applications, $M$ parametrizes a family of anchored rational curves, and $I$ is an incidence space for this family with projection $\pi:I\to M$. The family of curves maps to $X$ via the evaluation map $\ev:I\to X$. A point of the escaping fiber $E_z$ represents a curve anchored at $z$ together with a parameter at which the curve escapes from $Z$.

\begin{lem}[Escaping lemma] \label{escape}
Let $k$ be a number field, $X/k$ a smooth proper geometrically integral variety, $Z\subset X$ a reduced closed subscheme, and $U=X\setminus Z$. Let $M$ and $I$ be quasi-projective $k$-schemes with morphisms
\begin{equation}\label{escape-diagram}
\Anc:M\longrightarrow X,\qquad \pi:I\longrightarrow M,\qquad \ev:I\longrightarrow X,\qquad \evz=\Anc\circ\pi:I\longrightarrow X.
\end{equation}
We write a point of $I$ as $([C],t)$, where $[C]\in M$ and $t\in I_{[C]}=\pi^{-1}([C])$ formally. Assume there exists an open subscheme $E\subset I$ (an escaping locus) satisfying:
\begin{enumerate}[label=\textup{(E\arabic*)},itemsep=3pt]
\item $\ev(E)\subset U$;
\item both $\pi|_E:E\to M$ and $\evz|_E:E\to X$ are smooth;
\item for every scheme point $z\in |Z|$, the fiber
\[
E_z=E\times_{X,\evz}\Spec\kappa(z)
\]
is split over $\kappa(z)$.
\end{enumerate}
Then there exist a finite set $S_{\mathrm{esc}}$ of places and integral models $\XX,\ZZ,\U$ over $\O_{k,S_{\mathrm{esc}}}$ with the following property. For each finite place $v\notin S_{\mathrm{esc}}$ and each point $x\in\XX(\O_v)$ whose reduction lies in $\ZZ(\Fv)$, there is a nonempty $v$-adic open subset
\[
L_{v,x}\subset M_x(k_v)
\] 
such that every $[C]\in L_{v,x}$ admits a parameter $t\in I_{[C]}(k_v)$ with $\ev([C],t)\in\U(\O_v)$.
\end{lem}

\begin{proof}
Spread out the diagram \eqref{escape-diagram} and the open $E$. After enlarging a finite set $S$ of places, we have integral models over $\O_{k,S}$ with $\XX$ smooth and proper, $\ZZ$ reduced, $\E\to\M$ and $\E\xrightarrow{\evz}\XX$ smooth, and $\ev(\E)\subset\U$. Consider the base change
\[
f:\E\times_{\XX,\evz}\ZZ\longrightarrow\ZZ.
\]
By (E3), every scheme-theoretic fiber of its generic fiber over $k$ is split. Proposition~\ref{split-fiber-surjectivity}, applied to $f_k$, permits us to enlarge $S$ to a finite set $S_{\mathrm{esc}}$ and restrict the entire diagram so that
\[
(\E\times_{\XX}\ZZ)(\Fv)\longrightarrow\ZZ(\Fv)
\]
is surjective for every finite place $v\notin S_{\mathrm{esc}}$. Thus, for every $\bar z\in\ZZ(\Fv)$, we can choose a point $\bar e=(\ol{[C]},\bar t)\in\E_{\bar z}(\Fv)$.

For the anchor $x\in \XX(\O_v)$, take the fiber
\[
\E_x:=\E\times_{\XX,\evz,x}\Spec\O_v.
\]
If $\bar x=\bar z\in\ZZ(\Fv)$, then base change along $\Spec\Fv\to\Spec\O_v$ gives $\E_x\times_{\Spec\O_v}\Spec\Fv\simeq\E_{\bar z}$. Therefore $(\ol{[C]},\bar t)$ is an $\Fv$-point of $\E_x$. Since $\E\to\XX$ is smooth, its base change $\E_x\to \Spec \O_v$ is also smooth. By Hensel's lemma for smooth schemes \cite[IV$_4$, Th{\'e}or{\`e}me~18.5.17]{EGAIV4}, the point $(\ol{[C]},\bar t)$ lifts to an $\O_v$-point $([C]_v,t_v)$ of $\E_x$. By construction of $\E_x$, we have 
\[
\evz([C]_v,t_v)=x, \qquad \ev([C]_v,t_v)\in \U(\O_v).
\]

Consider $\ev: E(k_v)\to U(k_v)$ and the smooth projection $\pi_x:E_x(k_v)\to M_x(k_v)$. As the open subset $\ev^{-1}(\U(\O_v))\cap E_x(k_v)\subset E_x(k_v)$ contains the point $([C]_v,t_v)$ by the argument above, its image $L_{v,x}$ under $\pi_x$ is a nonempty $v$-adic open subset of $M_x(k_v)$ by the implicit function theorem. By definition, every $[C]\in L_{v,x}$ admits a parameter $t\in E_{[C]}(k_v)\subset I_{[C]}(k_v)$ with $\ev([C],t)\in\U(\O_v)$.
\end{proof}

%% file: 04_degree_four_del_pezzo_surfaces.tex
\section{Degree-Four del Pezzo Surfaces} 

Let $X/k$ be a degree-four del Pezzo surface over a number field with $X(k)\ne\varnothing$. Given a finite closed subset $Z\subset X$, we fix a rational anchor $x\in (X\setminus Z)(k)$ and cut $X$ by the hyperplanes $\langle x,T_yX\rangle$ as $y$ varies, adapting the construction of Segre and Manin \cite{Segre1943,ManinCubic1986}. A general section is a geometrically integral anticanonical quartic singular at $y$, and its normalization gives a pointed rational curve through $x$.

We show that a general quartic avoids $Z$ and verify the geometric hypotheses of the escaping lemma~\ref{escape} for the family of anchored quartics. The anchoring lemma~\ref{anchor} then yields arithmetic purity with Brauer--Manin obstruction.

\paragraph{Notation.}
In this section, let $K$ be a field with $\charf K\neq 2$, and let
\[
X=V(Q_1,Q_2)\subset\P^4_K
\]
be a smooth complete intersection of two quadrics, hence a del Pezzo surface of degree four. Let $Z\subset X$ be an arbitrary finite reduced closed subscheme, and write $U=X\setminus Z$. Let $B_i$ be the polar form of $Q_i$, normalized by $Q_i(u+v)=Q_i(u)+2B_i(u,v)+Q_i(v)$. We call the family of threefolds $V(sQ_1+tQ_2)$ with $[s,t]\in \P^1$ the pencil of quadrics generated by $Q_1$ and $Q_2$.

\subsection{Tangent quartics} \label{dp4-tangent-curves}

For $x,y\in X(K)$ with $(B_1(x,y),B_2(x,y))\ne(0,0)$, put
\begin{equation}\label{dp4-polar-pencil}
Q_{x,y}=B_2(x,y)Q_1-B_1(x,y)Q_2,\qquad H_{x,y}=T_yV(Q_{x,y}),\qquad C_{x,y}=X\cap H_{x,y}.
\end{equation}
The hyperplane $H_{x,y}$ contains $T_yX$ and $x$. By the adjunction formula, $-K_X\simeq \O_X(1)$ on the del Pezzo surface $X$ of degree four, so $C_{x,y}\in \lvert -K_X \rvert$ is an anticanonical quartic through $x$ and singular at $y$.

\begin{lem}\label{dp4-normalization}
The following assertions hold.

(i) Suppose that $C_{x,y}$ is geometrically integral. Then $C_{x,y}$ has a unique geometric singularity at $y$, and is smooth at $x$. Its normalization supplies a pointed morphism
\[
f_{x,y}:(\P^1_K,a)\longrightarrow (X_K,x).
\]

(ii) Suppose that $V(Q_{x,y})$ is a smooth quadric threefold and $y$ lies on no geometric line of $X$. Then $C_{x,y}$ is geometrically integral, and the conclusion of (i) holds.
\end{lem}

\begin{proof}
\noindent (i) Write $C=C_{x,y}$. By adjunction \cite[V, Exercise~1.3]{Hartshorne1977}, we have $2p_a(C)-2=C.(C+K_X)=0$, so $p_a(C)=1$. The tangent construction makes $C$ singular at $y$. If $C$ is geometrically integral, the genus--delta formula over $\overline{K}$ \cite[IV, Exercise~1.8]{Hartshorne1977} gives
\[
p_a(C_{\overline{K}})=g(\widetilde{C_{\overline{K}}})+\sum_{p\in\operatorname{Sing}(C_{\overline{K}})}\delta_p.
\]
Since $p_a(C)=1$ and $\delta_y\ge1$, the normalization has geometric genus zero, $y$ is the unique geometric singularity, and $\delta_y=1$.
The pairing condition gives $x\in C\setminus\{y\}$ since $B_i(y,y)=Q_i(y)=0$.
Hence $x$ is a smooth $K$-point of $C$ and lifts uniquely to a $K$-point $a$ of its normalization $\widetilde C$. Thus $\widetilde C\simeq\P^1_K$. 

\medskip

\noindent (ii) We verify this by explicitly constructing a normalization of $C$.

Denote the ambient space as $\P(V)$ with $V=K^5$, and let $B$ be the polar form of $Q=Q_{x,y}$. We work over the quadratic space $(V,Q)$.  We denote by $H$ the hyperplane $\langle y\rangle ^\perp$; then the tangent hyperplane $H_{x,y}$ of $V(Q)$ at $y$ is exactly $\P(H)$. We claim that the condition that $V(Q)$ is smooth implies that $V(Q)\cap \P(H)$ is a cone over a smooth conic with vertex $y$; algebraically,
\[
 \rk Q|_H =3, \quad B|_H(y,\cdot)=0.
\]
The second equality is the definition of $H=\langle y \rangle^\perp$. That $V(Q)$ is smooth implies that $B$ is a nondegenerate pairing, so $\dim \langle y\rangle^\perp=4$, and $\dim (\langle y \rangle^\perp)^\perp=\dim \langle y\rangle =1$. Therefore
\[
\operatorname{rad} B_H= H\cap H^\perp = \langle y \rangle.
\]
This proves the claim as $\rk Q_H=\dim H-\dim (\operatorname{rad} B_H)=3$.

We can choose coordinates $[u:w_1:w_2:w_3]$ on $\P(H)\cong \P^3$ with $y=[1:0:0:0]$ and $Q|_H=q(w_1,w_2,w_3)$ with $\rk (q)=3$. Replace $(Q_1,Q_2)$ by $(Q,Q')$ through a linear change of basis in the same pencil. The curve $C=\P(H)\cap X=V(Q|_H)\cap V_H(Q'|_H)$ is defined by the following equations in $\P(H)$:
\begin{equation}\label{dp4-cone}
q(w)=0,\qquad u\ell(w)+r(w)=0, \quad \deg(q,\ell,r)=(2,1,2),\quad \rk (q)=3.
\end{equation}
Let $D=V(q)\subset\P^2_K$. This is a smooth conic. Consider the projection from $y$:
\[
    \pr_y: C\setminus \{y\}\longrightarrow D,\qquad [u:w]\longmapsto [w].
\]
We claim that the following map $\phi$ defines a morphism inverse to $\pr_y$ on $D\setminus V_D(\ell)$:
\[
\phi:D\longrightarrow C,\qquad [w]\longmapsto [-r(w):\ell(w)w_1:\ell(w)w_2:\ell(w)w_3].
\]
If these four coordinates vanished at a point $[w]\in D(\overline{K})$, then $q(w)=\ell(w)=r(w)=0$. The line $L_w$ through $y$ in direction $[w]$ has geometric points
\[
L_w(\overline{K})=\{[s:tw]\in \P(H)(\overline{K}) \mid [s:t]\in \P^1(\overline{K})\}.
\]
By \eqref{dp4-cone}, this line would be contained in $C_{\overline{K}}$, giving a geometric line in $X$ through $y$, contrary to hypothesis. This proves the claim.

Through the isomorphism $C\setminus \{y\}\simeq D\setminus V_D(\ell)$ constructed above, we know that $C_{\overline{K}}$ is irreducible and generically reduced (i.e. satisfies $(R_0)$) since $D$ is geometrically integral and $C$ is of pure dimension $1$. Since $C_{\overline{K}}$ is an effective Cartier divisor on the smooth surface $X_{\overline{K}}$, it has no embedded points (i.e. satisfies $(S_1)$) by \cite{Stacks0B3S,Stacks0346}. By Serre's criterion for reducedness \cite{Stacks0344}, the curve $C_{\overline{K}}$ is reduced, hence integral.

\end{proof}

\begin{lem} \label{dp4-avoidance}
Fix $x\in X(K)$. There is a dense open subvariety $G_x\subset X$ such that every $y\in G_x$ satisfies the following conditions:

(i) $(B_1(x,y),B_2(x,y))\ne(0,0)$.

(ii) The quadric $V(Q_{x,y})$ is a smooth quadric threefold.

(iii) The point $y$ lies on no geometric line of $X$.

If $x\in U(K)$, we can further assume

(iv) The tangent quartic $C_{x,y}$ avoids $Z$, i.e., $C_{x,y}\cap Z=\varnothing$.
\end{lem}
\begin{proof}

(i) The linear forms $2B_i(x,\cdot)=dQ_i|_x$ are linearly independent by smoothness at $x$. If any linear combination $\lambda B_1(x,\cdot)+\mu B_2(x,\cdot)$ vanishes on all of $X$, it belongs to the ideal of $X$ which is generated by $Q_1,Q_2$, forcing $(\lambda,\mu)=(0,0)$. This implies that the common zero locus of $B_i(x,\cdot)$ forms a proper closed subset of $X$.

(ii) We locate the locus where $V(Q_{x,y})$ is singular. Let $A_i$ be the symmetric matrix representing $Q_i$, and write 
\begin{equation}\label{dp4-pencil-discriminant}
    \delta(s,t)=\det (sA_1+tA_2)\in K[s,t],\quad \Delta=V(\delta)\subset \P^1
\end{equation}
for the discriminant of the pencil $\langle Q_1,Q_2\rangle$ and its zero locus, respectively. The discriminant is homogeneous of degree five in $s,t$. Then $V(sQ_1+tQ_2)$ is singular if and only if $\delta(s,t)=0$. By a classical result (see for instance \cite[Proposition~3.26]{Wittenberg2007}), the discriminant $\delta(s,t)$ is nonzero and separable as our surface $X$ is smooth. This means the pencil $\langle Q_1,Q_2\rangle$  has five distinct singular geometric members.

Consider the rational map
\begin{equation}\label{dp4-pencil-map}
    P: X\times X \dashrightarrow \P^1,\quad (x,y)\mapsto [B_2(x,y):-B_1(x,y)].
\end{equation}
Write $P_x=P(x,\cdot)$ on the open locus in (i). The argument for (i) shows that no nonzero linear combination of the two forms vanishes on $X$, so $P_x$ is nonconstant and hence dominant. Thus $P_x^{-1}(\Delta)$ is a proper closed subset of the open locus in (i).

(iii) There are exactly $16$ geometric lines on the del Pezzo surface $X$ of degree $4$ by \cite[V, Exercise 4.13]{Hartshorne1977}. Their union
\begin{equation}\label{dp4-lines}
    L_X=\bigcup_{i=1}^{16}L_i\subset X
\end{equation}
is a proper closed subset of $X$.

(iv) Assume $x\in U(K)$ and let $z\in Z$ be a geometric point, so $z\ne x$. For $y$ satisfying (i), membership $z\in C_{x,y}$ is given by the equation
\[
F_{x,z}(y)=B_2(x,y)B_1(z,y)-B_1(x,y)B_2(z,y)=0.
\]

We define the incidence variety
\[
    \mathcal{I}_{x,Z}=\{(y,z)\in X\times Z\mid F_{x,z}(y)=0\}, \quad W_{x,Z}=\pr_X(\mathcal{I}_{x,Z}).
\]
By properness of $\pr_X$, we know $W_{x,Z}$ is a closed subvariety of $X$. We now prove that it is not all of $X$.

By simultaneous diagonalization \cite[Proposition~3.28]{Wittenberg2007}, after passing to an algebraic closure and replacing $(Q_1,Q_2)$ by another basis of the same pencil (with $Q_1$ chosen nonsingular), we may arrange
\[
Q_1=\sum_{i=0}^{4}Z_i^2,\qquad Q_2=\sum_{i=0}^{4}\lambda_iZ_i^2, \qquad \lambda_i\ne\lambda_j\quad(i\ne j).
\]
Changing the basis of the pencil multiplies $F_{x,z}$ by a nonzero scalar. In these coordinates, its mixed-term expansion is, up to a nonzero scalar,
\[
        F_{x,z}(y)= \sum_{i,j} (\lambda_i-\lambda_j) x_iz_jy_iy_j =\sum_{i<j}(\lambda_i-\lambda_j) (x_iz_j-x_jz_i)y_iy_j.
\]
If $F_{x,z}$ vanished identically on $X$, it would belong to $I_X(2)$, the degree $2$ part of the ideal of $X$. This space is generated by $Q_1$ and $Q_2$, which contain only diagonal terms. Hence every mixed coefficient would vanish, forcing $x_iz_j=x_jz_i$ for all $i,j$, and thus $x=z$, a contradiction. For each geometric puncture $z$, the condition is therefore a proper closed condition. As $Z$ is finite, the locus $W_{x,Z}$ is a proper closed subset of $X$.

Take $G_x$ to be the complement of $P_x^{-1}(\Delta)\cup L_X$ in the open locus in (i). When $x\in U(K)$, remove $W_{x,Z}$ as well.
\end{proof}

\subsection{Escaping for anchored quartics} \label{dp4-escaping}

We introduce the family $M$ of anchored tangent quartic curves.

\begin{defn}\label{dp4-curve-family}
Define $M\subset X\times X$ as the open locus of pairs $(x,y)$ satisfying all the following conditions:

(i) $(B_1(x,y),B_2(x,y))\ne(0,0)$.

(ii) The quadric $V(Q_{x,y})$ is a smooth quadric threefold.

(iii) The point $y$ lies on no geometric line of $X$.

On the locus in (i), conditions (ii) and (iii) are equivalent to $P(x,y)\notin\Delta$ and $y\notin L_X$, respectively.
Here $\Delta$, $P$, and $L_X$ are defined in \eqref{dp4-pencil-discriminant}, \eqref{dp4-pencil-map}, and \eqref{dp4-lines}, respectively.
\end{defn}

We use the point $[C]=(x,y)\in M$ to parametrize the tangent quartic $C_{x,y}$ in \eqref{dp4-polar-pencil}, and let $C=C_{x,y}$ be the curve on $X$ represented by $[C]$. The anchor morphism is the projection:
\[
\qquad \Anc:M\longrightarrow X,\quad [C]\mapsto x.
\]
 Define the incidence varieties
\begin{equation}\label{dp4-incidence}
\mathcal I=\{([C],t)\in M\times X \mid t\in C\}, \qquad I=\Sm(\I \to M),
\end{equation}
equipped with projections
\[
    \pi:I\to M,\quad \ev:I\to X, \quad  \evz=\Anc\circ \pi:I\to X.
\]
Define the escaping locus
\begin{equation}\label{dp4-escaping-locus}
E=\ev^{-1}(U)\subset I.
\end{equation}

\begin{lem}\label{dp4-escape-fibers} The following statements hold.

    (i) The projection $\pi_\I :\I \to M$ is flat of relative dimension $1$. Hence, the fiber $\pi^{-1}([C])$ is $C^{\sm}=C\setminus\{y\}$ for $[C]=(x,y)$, which is geometrically integral.

    (ii) The morphism $\Anc:M\to X$ is smooth, and every fiber $M_x$ is smooth and geometrically integral of dimension two.

    (iii) Both $\pi:I\to M$ and $\evz:I\to X$ are smooth.

    (iv) For each scheme point $z\in Z$, the fiber of the escaping locus at $z$
\[
E_z=(\evz|_E)^{-1}(z)=\{([C],t) \mid [C]\in M_z,\;t\in C^{\sm}\setminus Z\}
\]
is geometrically integral and of dimension three.
\end{lem}
\begin{proof}

(i) It suffices to prove that $\pi_\I$ is flat. If so, $\pi^{-1}([C])=C^{\sm}=C\setminus\{y\}$ for $[C]=(x,y)$ by the fiberwise criterion of smoothness and Lemma~\ref{dp4-normalization}, and the curve $C^\sm$ is geometrically integral. 

The incidence variety $\I\subset M\times X$ is defined by the condition $t\in H_{x,y}$ for $(x,y,t)\in M\times X$. Hence, it is the zero locus of the section
\[
  F(x,y,t) = B_2(x,y)B_1(y,t)-B_1(x,y)B_2(y,t)
\]
of the invertible sheaf $\mathcal O_{X^3}(1,2,1)|_{M\times X}$. This means $\I\subset M\times X$ is a closed locally principal subscheme. Now $M\times X\to M$ is flat, and the fibers of $\I\subset M\times X$ over $[C]$ are exactly $C\subset X$. By definition, the tangent quartic $C\subset X$ is a hyperplane section, thus an effective Cartier divisor.  Therefore $\I\subset M\times X$ is a relative effective Cartier divisor over $M$ by \cite{Stacks062Y}, which implies that $\I\to M$ is flat.

(ii) The space $M$ is an open subset of $X\times X$, and $\Anc$ is the restriction of the first projection. Thus it is smooth. For fixed geometric $x\in X$, the fiber $M_x\subset \{x\}\times X\cong X$ is a nonempty open subvariety by Definition~\ref{dp4-curve-family} of $M$ and Lemma~\ref{dp4-avoidance}. Hence, $M_x$ is smooth and geometrically integral of dimension two.

(iii) By definition $I=\Sm(\mathcal I\to M)$, so $\pi$ is smooth, and then $\evz=\Anc\circ\pi$ is smooth as well. 

(iv) Consider the morphism $\pi_z:E_z\to M_z$ as the pullback of the smooth morphism $\pi|_E:E\to M$ along $z\to X$. Then the smoothness of $M_z$ by (ii) gives the smoothness of $E_z$, which implies that $E_z$ is geometrically reduced.

Work over $\ol{\kappa(z)}$. The fiber of $\pi_z$ over $[C]\in M_z$ is $C^\sm\setminus Z$, which is a nonempty open subset of $C^\sm$, thus being irreducible of dimension $1$ by (i). The smooth morphism $\pi_z: E_z\to M_z$ is open, with all fibers irreducible of dimension $1$, and the fact that $M_z$ is irreducible of dimension $2$ by (ii) implies that $E_z$ is irreducible of dimension $3$ by \cite{Stacks037A}.
\end{proof}

\begin{cor} \label{dp4-local-lifting}
Let $k=K$ be a number field. There exist models $\XX,\ZZ,\U$ of $(X,Z,U)$ outside a finite set $S_{\mathrm{esc}}\subset \Omega_k$ of places, such that for every finite $v\notin S_{\mathrm{esc}}$ and $x\in X(k_v)=\XX(\O_v)$ with reduction $\bar x\in\ZZ(\Fv)$, there is a nonempty $v$-adic open subset
\[
L_{v,x}\subset M_{x}(k_v)\subset X(k_v)
\]
with the following property: each curve represented by $[C]_v\in L_{v,x}$ admits a smooth integral evaluation over $\U/\O_v$, i.e., there exists
\[
t_v\in C_v^{\sm}(k_v)\cap\U(\O_v).
\]
\end{cor}
\begin{proof}
Apply the escaping lemma~\ref{escape} to the diagram \eqref{dp4-incidence} and the open $E$ in \eqref{dp4-escaping-locus}, using Lemma~\ref{dp4-escape-fibers} to verify its geometric hypotheses.
\end{proof}

\subsection{Arithmetic purity} \label{dp4-global}

Let $k$ be a number field. For a degree-four del Pezzo surface with $X(k)\ne\varnothing$, Salberger--Skorobogatov's theorem \cite[Theorem 0.1]{SalbergerSkorobogatov1991} gives weak approximation with Brauer--Manin obstruction on $X$. The geometric rationality of $X$ implies finiteness of $\Br(X)/\Br_0(X)$ by \cite[14.1.(6)]{ColliotSkorobogatov2021}. The following theorem now formally follows from the anchoring lemma and results developed in this section.

\begin{thm}\label{dp4-purity} Let $X/k$ be a del Pezzo surface of degree four with $X(k)\ne\varnothing$ over a number field $k$. For every finite closed subset $Z\subset X$, $U=X\setminus Z$ satisfies
\[
\ol{U(k)}^{\,U(\A_k)}=U(\A_k)^{\Br(U)}.
\]
\end{thm}
\begin{proof}
The theorem of Salberger--Skorobogatov provides $\WA$--BM on the proper $X$ as $X(k)\neq \varnothing$. Hence, Lemma~\ref{wa-bm-open} gives $\WA$--BM on $U$. We verify the hypothesis of the anchoring lemma~\ref{anchor} with $V=U$.

Let $\U/\O_{k,S_a}$ be an integral model of $U$ with $S_a\supset S_{\mathrm{esc}}\cup S_B$ where $S_{\mathrm{esc}}$ comes from Corollary~\ref{dp4-local-lifting} and $S_B$ comes from Lemma~\ref{brauer-moving}.  Fix a rational anchor $x\in U(k)$ and a finite set $S$ of finite places outside $S_a$. For every $v\in S$ with $x\notin\U(\O_v)$, Corollary~\ref{dp4-local-lifting} supplies a nonempty $v$-adic open subset $L_{v,x}\subset M_x(k_v)$.

By Lemma~\ref{dp4-avoidance}, the set of moving points $G_{x}\subset M_x \subset X$ for which $C \cap Z=\varnothing$ is a nonempty Zariski-open subset. Apply Lemma~\ref{brauer-moving} to the places in $S$ where $x\notin\U(\O_v)$, the corresponding $v$-adic open subsets $L_{v,x}$, and $G=G_{x}\subset M_x\subset X$. We obtain one $k$-rational point $[C]\in G_x(k)$ belonging to $L_{v,x}$ at each of those places.
By Lemma~\ref{dp4-normalization}, the normalization of $C$ provides
\[
f_C:(\P^1_k,a)\longrightarrow(U,x).
\] For places $v\in S$ where $x\in \U(\O_v)$, we have $f_C(a)\in \U(\O_v)$. For places $v\in S$ where $x\notin \U(\O_v)$, we have $\bar x_v\in \mathcal{Z}(\Fv)$. The definition of $L_{v,x}$ and the choice of $[C]$ provide a point $t_v\in C^\sm(k_v)\cap \U(\O_v)$. Since the normalization is an isomorphism above the smooth locus, $t_v$ has a unique lifting $b_v\in\P^1(k_v)$ with $f_C(b_v)=t_v\in\U(\O_v)$. Thus the hypothesis of the anchoring lemma~\ref{anchor} is satisfied, and $U$ satisfies strong approximation with Brauer--Manin obstruction.
\end{proof}

%% file: 05_cubic_hypersurfaces.tex
\section{Cubic Hypersurfaces}\label{cubic-hypersurfaces}

Let $X/k$ be a smooth cubic hypersurface of dimension $n\ge 2$ over a number field. The tangent cubic construction and the secant involution were introduced by Segre and Manin in the study of cubic surfaces \cite{Segre1943,ManinCubic1986}. To construct pointed rational curves on $X$, we fix a general rational anchor $x$ and vary $y\in X\cap T_xX$. We choose a line $\ell$ through $y$ in $T_xX\cap T_yX$ and a plane $\Pi\subset T_yX$ with $\Pi\cap T_xX=\ell$. For general choices, $X\cap\ell=2y+r$. Composing the normalization of the singular plane cubic $X\cap\Pi$ with the secant involution $\tau_x$ gives a pointed rational curve through $x$, since $\tau_x$ sends the residual point $r\in T_xX\cap X$ to $x$.

We show that a general member of this family avoids $Z$ and verify the geometric hypotheses of the escaping lemma~\ref{escape}. The anchoring lemma~\ref{anchor} then yields arithmetic purity with Brauer--Manin obstruction.

\paragraph{Notation.}
Let $K$ be a field of characteristic zero, $V$ a $K$-vector space of dimension $n+2$, and $\P(V)$ the space of one-dimensional subspaces of $V$. Let 
\[
X=V(F)\subset \P(V)
\]
be a smooth cubic hypersurface of dimension $n\ge 2$ where $F$ is a cubic form. Let $Z$ be a reduced closed subvariety of $X$ with $\codim_X Z\ge 2$, and let $U=X\setminus Z$.

\subsection{Tangent sections and residual maps}

For $p\in X(K)$, choose a nonzero lift $\widehat{p}\in V$ and write $dF_p\in V^\vee$ for the differential of $F$ at $\widehat{p}$. (Its projective class is independent of the lift.) The corresponding linear and projective tangent hyperplanes are given by
\[
 \widehat{T}_pX=\ker dF_p\subset V,
 \qquad T_pX=\P(\widehat{T}_pX).
\]
 To produce rational curves, we introduce the tangent hyperplane section
\[
 S_p=X\cap T_pX.
\]
 The partial derivatives of $F$ define the Gauss morphism
 \[
\gamma:X\longrightarrow\P(V^\vee),\quad p\longmapsto[dF_p].
 \]
 This is well-defined over $X$ by smoothness of $X$. The Gauss morphism is finite since it is proper and the line bundle $\gamma^*\mathcal O_{\P(V^\vee)}(1)=\mathcal O_X(2)$ is ample.

We say a geometric point $p$ of $X$ is an Eckardt point if $S_p$ is a cone with vertex $p$. Let $E_X\subset X$ denote the reduced closed subset of Eckardt points, which is finite; see \cite[Theorem~4.2]{CoolsCoppens2010}. When $n=2$, let $L_X$ be the union of the $27$ geometric lines on $X$. We put
\[
 X^\circ=
 \begin{cases}
   X\setminus L_X,&n=2,\\
   X\setminus E_X,&n\ge3.
 \end{cases}
\]

\begin{lem}\label{cubic-tangent-sections}
For $p\in X(K)$, the section $S_p$ is geometrically integral with finite singular locus when (i) $n\geq3$ or (ii) $n=2$, $p\notin L_X$.
\end{lem}
\begin{proof}
Work over $\overline{K}$. Fix $y\in S_p$ and its lift $\widehat y\in \widehat T_pX$. The chain rule gives 
\[
d(F|_{T_pX})_{y}=dF_{y}|_{T_pX}.
\]
The Jacobian criterion applied to $F|_{T_pX}$ says that $y$ is singular on $S_p$ exactly when $dF_y|_{T_pX}=0$, which is equivalent to $T_yX=T_pX$. Conversely, if $T_yX=T_pX$, then $y\in T_yX=T_pX$, and hence $y\in S_p$. We have therefore proved the equality of closed subsets
\[
 \operatorname{Sing}(S_p)=\{y\in S_p \mid T_yX=T_pX\}
 =\gamma^{-1}(\gamma(p)).
\]
The singular locus is finite because the Gauss morphism is finite.

We have $S_p=X\cap T_pX$ with $T_pX \cong \P^n$. A reducible or nonreduced cubic $S_p$ in $\P^n$ contains a hyperplane $\Pi$. If $n\geq3$, write $\Pi=V(L_1,L_2)$ in $\P^{n+1}$ and factorize $F=L_1Q_1+L_2Q_2$. The two quadrics have a common zero on $\Pi$, giving a singular point of $X$, a contradiction. On a surface a reducible plane cubic singular at $p$ has a line through $p$: if a line component misses $p$, the residual conic is singular at $p$ and splits into lines there. The same argument covers repeated components.
\end{proof}

As preparation for introducing two critical residual maps, we introduce the splitting coordinates centred at $p\in X(K)$. Choose a $K$-linear complement $V_p$ of $\langle p\rangle=K\widehat{p}$ and use the following coordinates on $\P(V)$:
\begin{equation}\label{cubic-splitting}
 V=\langle p\rangle\oplus V_p,\qquad
 [s:u]=[s\widehat{p}+u]\in\P(V)
 \quad(s\in K,\ u\in V_p,\ (s,u)\ne(0,0)).
\end{equation}
Expanding the cubic form $F$ defining $X$ in the coordinates of \eqref{cubic-splitting} gives
\begin{equation}\label{cubic-coordinates}
 F(s\widehat{p}+u)=s^2 L_p(u)+sQ_p(u)+R_p(u),
 \qquad \deg(L_p,Q_p,R_p)=(1,2,3),
\end{equation}
where the three coefficients are homogeneous forms on $V_p$. The coefficient of $s^3$ is $F(\widehat{p})=0$, and $L_p=dF_p|_{V_p}\ne0$. Restricting to the tangent hyperplane gives the equation of $S_p$ and the coordinate criterion for an Eckardt point:
\begin{equation}\label{cubic-eckardt}
 S_p=V\bigl(sQ_p(u)+R_p(u)\bigr)\subset\P(\langle p\rangle\oplus\ker L_p),
 \qquad p\in E_X\ \Longleftrightarrow\ Q_p|_{\ker L_p}=0.
\end{equation}
Indeed, the equation is independent of $s$ exactly in the latter case.

\medskip
We use $x\in X$ for the anchor and $y\in X$ for the point at which tangent lines are taken.

For $y\in X$, we introduce the space parametrizing lines $\ell$ tangent to $X$ at $y$:
\[
 \mathcal T_y
 =\{[\ell] \mid \ell\text{ is a line},\ y\in\ell\subset T_yX\}.
\]
We further have the description $\mathcal{T}_y= \P(\ker L_y)= \P\big(\widehat T_yX/\langle y\rangle\big)$. Adding the condition that the line $[\ell]\in \mathcal{T}_y$ lie in $T_xX$, we have the space
\[
 \mathcal T_y^x
 =\{[\ell] \mid \ell\text{ is a line},\ y\in\ell\subset T_xX\cap T_yX\}, \quad (y\in S_x^\sm).
\]
Equivalently, $\mathcal T_y^x=\P\big((\widehat T_xX\cap\widehat T_yX)/\langle y\rangle\big)$. For $y\in S_x$, the condition $y\in S_x^{\sm}$ is equivalent to $T_yX\ne T_xX$.

\bigskip

Now, we introduce two residual maps. In the coordinates of \eqref{cubic-coordinates} at $x$, the \emph{secant involution} is
\begin{equation}\label{cubic-secant}
 \tau_x:X\dashrightarrow X,\qquad
 [s:u]\longmapsto[-sL_x(u)-Q_x(u):L_x(u)u].
\end{equation}
Geometrically, the secant involution \eqref{cubic-secant} maps a point $x'$ to the residual point $(\langle x,x' \rangle\cap X)-x-x'$. Here are two crucial properties of the secant involution. (i) $\tau_x$ defines an involution on $X\setminus S_x$. (ii) $\tau_x$ contracts the whole $S_x\setminus B_x$ to the point $x$, where $B_x$ is the base locus of $\tau_x$.

A line $\ell\in \mathcal T_y$ tangent to $X$ at $y$ is represented by $[u]\in\P(\ker L_y)$ in the coordinates of \eqref{cubic-coordinates}. We define the \emph{tangent residual map} by
\begin{equation}\label{cubic-tangent-map}
 \rho_y:\mathcal T_y\dashrightarrow S_y,\qquad
 [\ell]=[u]\longmapsto[-R_y(u):Q_y(u)u].
\end{equation}
Geometrically, for $\ell\not\subset X$, it maps a line $\ell\in \mathcal{T}_y$ tangent to $X$ at $y$ to the residual point $(\ell \cap X)-2y$. We point out that for $n=2$ and $y\in X^\circ$, the residual map $\rho_y$ is the normalization of the plane cubic $S_y$.

When $y\in X^\circ(K)$, the section $S_y$ is geometrically integral by Lemma~\ref{cubic-tangent-sections} and $Q_y|_{\ker L_y}\not\equiv0$ by definition of $E_X$ and the description in \eqref{cubic-eckardt}. The projection from $y$
\[
  \pr_y : S_y\setminus \{y\} \rightarrow \T _y, \qquad [s,u]\mapsto [u]
\]
is inverse to $\rho_y$ on $[s\widehat{y}+u]\in S_y$ with $Q_y(u)\ne0$. Thus 
\begin{equation}\label{cubic-tangent-birationality}
  \rho_y:\mathcal T_y\simeq\P_K^{n-1}\dashrightarrow S_y\;\;  \text{ is $K$-birational }\; (y\in X^\circ(K)).
\end{equation}

The base loci of rational maps $\tau_x$ in \eqref{cubic-secant} and $\rho_y$ in \eqref{cubic-tangent-map} are
\begin{equation}\label{cubic-base-loci}
B_x=\{x\}\cup\!\!\bigcup_{\substack{x\in\lambda\subset X\\\lambda\ {\rm a\ line}}}\!\lambda \subset X,
\qquad A_y=\{\text{lines }[\ell] \mid y\in \ell\subset X\} \subset\mathcal T_y\quad(y\in X^\circ).
\end{equation}

\begin{lem}\label{cubic-base-codimension}
For $p\in X^\circ$, write $A_p$ and $B_p$ for the loci in \eqref{cubic-base-loci} with centre $p$. Then
\[
 \codim_{\mathcal T_p}A_p\ge2,\qquad \codim_X B_p\ge2.
\]
In particular, when $n=2$, we have $A_p=\varnothing$ and $B_p=\{p\}$.
\end{lem}
\begin{proof}
Work over an algebraic closure of $\kappa(p)$. By Lemma~\ref{cubic-tangent-sections} and $p\in X^\circ$, the polynomial $sQ_p(u)+R_p(u)$ defining $S_p$ in $T_p X=\P(\langle p \rangle \oplus \ker L_p)$ is irreducible and $Q_p|_{\ker L_p}\not\equiv0$. If $A_p=V(Q_p,R_p)$ in $\T_p=\P(\ker L_p)$ had a component of codimension one in $\mathcal T_p$, its defining irreducible homogeneous polynomial would divide both $Q_p$ and $R_p$, contradicting the irreducibility of $sQ_p+R_p$. Thus $\codim_{\mathcal T_p}A_p\ge2$.

By definition, the locus $B_p$ is the union of $\{p\}$ and the lines parametrized by $A_p$. If $A_p$ is empty, then $B_p=\{p\}$; otherwise $\dim B_p=\dim A_p+1\le n-2$. This proves $\codim_X B_p\ge2$, and for $n=2$ the codimension bound on $A_p\subset\P^1$ forces $A_p=\varnothing$.
\end{proof}

\subsection{Anchored curves}
 
\begin{defn}\label{cubic-curve-family}
The moduli space $M$ parametrizes anchored curves $[C]=(x,y,[\ell],[\Pi])$ consisting of the following data. 

(i) an anchor point $x\in X$,

(ii) an auxiliary point $y\in S_x^\sm \cap X^\circ$ (i.e., $y\in X^\circ, dF_x(y)=0,\gamma(x)\neq\gamma(y)$),

(iii) a line $\ell$ tangent to $X$ at $y$ lying on $T_xX\cap T_yX$ (i.e., $[\ell]\in \mathcal T_y^x$),

(iv) a plane $\Pi\subset T_y X$ containing the line $\ell$ (i.e., $[\Pi]\in \P(\widehat{T}_y X/ \widehat{\ell})$). 

\medskip

Let $L_\Pi=\P(\widehat \Pi / \langle y \rangle)\subset \mathcal{T}_y$ be the projective line corresponding to the plane $\Pi\subset T_y X$. We have $[\ell]\in L_\Pi$ as $\ell \subset \Pi$. If the anchored curve $[C]$ further satisfies the condition

\medskip
($*$)$L_\Pi\cap A_y=\varnothing$ and $\rho_y(L_\Pi)\cap B_x=\varnothing$,
\medskip

\noindent the pointed rational curve corresponding to $[C]$ is
\begin{equation}\label{cubic-pointed-map}
 f_C=\tau_x\circ\rho_y|_{L_\Pi}:L_\Pi\longrightarrow X,
 \qquad [\ell]\longmapsto x.
\end{equation}
Here, $\rho_y([\ell])\in S_x\setminus B_x$ by definition, so $\tau_x(\rho_y([\ell]))=x$.
\end{defn}

We have the natural projection and the fiber of the family
\begin{equation}\label{cubic-anchor-map}
 \Anc:M\longrightarrow X,\quad (x,y,[\ell],[\Pi])\longmapsto x,\qquad
 M_x=M\times_{X}\Spec\kappa(x).
\end{equation}

For fixed suitable points $x,y$ in the construction \ref{cubic-curve-family} of $M_x$, it remains to choose a point $[\ell]\in \T^x_y= \P((\widehat{T}_y X\cap \widehat{T}_x X)/\langle y \rangle)$ and a point $[\Pi]\in \P(\widehat{T}_yX/\widehat{\ell})$. This leads to the following lemma.

\begin{lem}\label{cubic-anchor-fiber}
For $x\in X(K)$, the projection $M_x\to S_x^{\sm}\cap X^\circ$ is the composite of two projective bundle projections, each with fiber $\P^{n-2}$. If $n\ge3$, or if $n=2$ and $x\notin L_X$, then $M_x$ is nonempty, smooth and geometrically integral. If $x\in X^\circ(K)$, then $M_x$ is also $K$-rational.
\end{lem}
\begin{proof}
We sketch the realization of vector bundles $\mathcal V$ and $\mathcal W$ of ranks $n$ and $n-1$ on $B=S_x^{\sm}\cap X^\circ$, with fibers $\widehat T_yX/\langle y\rangle$ and $(\widehat T_xX\cap\widehat T_yX)/\langle y\rangle$.

Let $\mathcal S=\mathcal O_B(-1)\subset V\otimes_K\mathcal O_B$ and $\mathcal G=(\gamma|_B)^*\mathcal O_{\P(V^\vee)}(-1)\subset V^\vee\otimes_K\mathcal O_B$ be the tautological line bundles. Evaluation $V\otimes_K\mathcal O_B\to\mathcal G^\vee$ has kernel $\mathcal H$, with $\mathcal H_y=\widehat T_yX$. Euler's identity gives $\mathcal S\subset\mathcal H$. Put $\mathcal V=\mathcal H/\mathcal S$. Since $B\subset T_xX$, projection induces $\varphi:\mathcal V\to(V/\widehat T_xX)\otimes_K\mathcal O_B$, which is surjective because $T_yX\ne T_xX$ on $B$. The defining exact sequences of $\mathcal V$ and $\mathcal W$
\[
 \begin{aligned}
 0&\longrightarrow\mathcal V\longrightarrow (V\otimes_K\mathcal O_B)/\mathcal S
   \longrightarrow\mathcal G^\vee\longrightarrow0,\\
 0&\longrightarrow\mathcal W\longrightarrow\mathcal V
   \xrightarrow{\varphi}(V/\widehat T_xX)\otimes_K\mathcal O_B\longrightarrow0
 \end{aligned}
\]
split locally since their targets are line bundles. 

Let $p:P_1=\P_B(\mathcal W)\to B$, with tautological line $\mathcal A=\mathcal O_{P_1}(-1)\subset p^*\mathcal W$. By Definition~\ref{cubic-curve-family}, the subsequent choice of $\Pi$ is parametrized by $P_2=\P_{P_1}(p^*\mathcal V/\mathcal A)\to P_1$. Both projective bundles have fiber $\P^{n-2}$, and $M_x=P_2$.

Suppose $n\ge3$, or $n=2$ and $x\notin L_X$. By Lemma~\ref{cubic-tangent-sections}, the section $S_x$ is geometrically integral with finite singular locus. The open subset $B$ is nonempty because $E_X$ is finite when $n\ge3$ and an integral plane cubic cannot be contained in $L_X$ when $n=2$. Since $B$ is nonempty, smooth and geometrically integral, the same is true of $M_x$ by the projective bundle construction.

If $x\in X^\circ(K)$, the tangent residual map $\rho_x$ in \eqref{cubic-tangent-birationality} shows that $B$ is $K$-rational. Projective bundles trivialize over dense open subsets, so $M_x$ is $K$-rational.
\end{proof}

\begin{lem}\label{cubic-avoidance}
Let $Z\subset X$ be closed of codimension at least two. For $x\in(X^\circ\setminus Z)(K)$ the following avoidance locus is open and dense in the fiber $M_x$:
\[
 G_x=\{(y,[\ell],[\Pi])\in M_x \mid L_\Pi\cap A_y=\varnothing,\ 
 \rho_y(L_\Pi)\cap B_x=\varnothing,\ f_C(L_\Pi)\subset U\}.
\]
The conditions are imposed successively, so each image is taken under a morphism. On $G_x$ the map \eqref{cubic-pointed-map} is a pointed morphism $(L_\Pi,[\ell])\to(U,x)$.
\end{lem}
\begin{proof}
Work over $\overline{K}$. Put $Y=S_x^{\sm}\cap X^\circ$, and write $[C]=(y,[\ell],[\Pi])$. By definition, $G_x$ is open in the integral space $M_x$. Hence, it suffices to prove that $G_x\subset M_x$ is nonempty.

\smallskip\noindent\textbf{Step 1: Bad loci.}
Consider the locus
\[
 W=B_x\cup\overline{\tau_x(Z\setminus S_x)}\subset X.
\]
Since $\tau_x$ is an isomorphism off $S_x$, Lemma~\ref{cubic-base-codimension} gives $\dim W\le n-2$. Define
\[
 \mathscr B_0=\{[C]\in M_x \mid y\in W\},\qquad
 \mathscr B_A=\{[C]\in M_x \mid L_\Pi\cap A_y\ne\varnothing\},\qquad
 M_x^\circ=M_x\setminus(\mathscr B_0\cup\mathscr B_A).
\]
Over $M_x^\circ$, the residual map is defined on the whole universal line. Set
\[
 \mathscr I_W=\{([C],t) \mid [C]\in M_x^\circ,\ t\in L_\Pi,\ \rho_y(t)\in W\},\qquad
 \mathscr B_W=\operatorname{pr}_{M_x^\circ}(\mathscr I_W),
\]
and $\mathscr B=\mathscr B_0\cup\mathscr B_A\cup\overline{\mathscr B_W}^{\,M_x}$. The universal line is projective over the parameter space, so $\mathscr B_0$ and $\mathscr B_A$ are closed in $M_x$ and $\mathscr B_W$ is closed in $M_x^\circ$. Hence $\mathscr B$ is closed. We claim
\[
M_x\setminus \mathscr B \subset G_x.
\]
For $[C]\in M_x\setminus \mathscr B$, we have $L_\Pi\cap A_y=\varnothing$ and $\rho_y(L_\Pi)\cap W=\varnothing$. The morphism $f_C=\tau_x\circ \rho_y|_{L_\Pi}$ is well defined as $B_x\subset W$. Since $x\notin Z$, the preimage of $Z$ under $\tau_x$ should be contained in $\ol{\tau_x(Z\setminus S_x)}\subset W$, so $f_C(L_\Pi)\subset U$. This proves the claim. Hence, it suffices to prove the following dimension count:
\[
\dim\mathscr B<\dim M_x.
\]

\smallskip\noindent\textbf{Step 2: Simple dimension count.} The projection $M_x\longrightarrow Y$ has fiber 
\[
M_{x,y}=\{([\ell],[\Pi])\mid [\ell]\in \T^x_y, [\Pi]\in \P( \widehat{T}_y X/ \widehat{\ell})\}
\]
of dimension $(n-2)+(n-2)$. Hence 
\[
\dim M_x=\dim Y+\dim M_{x,y}=3n-5,\qquad \dim\mathscr B_0\le \dim W+\dim M_{x,y}\le3n-6.
\]

Consider the incidence scheme $\mathscr I_A=\{([C],t) \mid t\in L_\Pi\cap A_y\}$ and projections
\[
 \mathscr I_A\xrightarrow{\pi_A}\{(y,t) \mid y\in Y,\ t\in A_y\}\xrightarrow{p_A} Y.
\]
For fixed $y$ and $t\in A_y$, the fiber of $\pi_A$ over $(y,t)$ depends on the choices $([\ell],[\Pi])$ with $t\in L_\Pi$. If $[\ell]=t$, $[\Pi]$ varies in $\P(\widehat{T}_y X/\widehat{\ell})$ of dimension $n-2$. Otherwise, $L_\Pi=\langle[\ell],t\rangle$ is determined by $[\ell]$ varying in the space $\T^x_y$ of dimension $n-2$. Hence the projection $\pi_A$ has fibers of dimension at most $n-2$. By Lemma~\ref{cubic-base-codimension}, the projection $p_A$ has fibers of dimension at most $n-3$. Thus 
\[
\dim\mathscr B_A\le\dim\mathscr I_A\le3n-6.
\]

\smallskip\noindent\textbf{Step 3: Locus over $W$.}
Consider
\[
 \mathscr I_W\xlongrightarrow{\pi_W} D_W\xlongrightarrow {p_W} W,\qquad
 ([C],t)\longmapsto(y,q=\rho_y(t))\longmapsto q,
\]
where $D_W=\{(y,q)\in(Y\setminus W)\times W \mid q\in T_yX\}$. For every point $([C],t)\in \mathscr I_W$ over the point $(y,q)\in D_W$, the direction $t$ is determined as $t=[\langle y,q\rangle]$. Therefore the fiber of $\pi_W$ is determined by the choices $([\ell],[\Pi])$ with $t\in L_\Pi$ and has dimension at most $n-2$ by the same argument in Step 2. 

For the projection $p_W:D_W\to W$, fix $q\in W$ and choose a lift $\widehat q\in V$. Its fiber is
\[
 (D_W)_q=\{y\in Y\setminus W \mid \partial_qF(y)=0\},\qquad
 \partial_qF(\widehat{y})=dF_y(\widehat q).
\]
(Here, $\partial_qF$ is exactly the derivative $\frac{\partial F}{\partial \widehat{q}}$ of $F$ in the direction $\widehat{q}$.)
Since $S_x$ is integral of dimension $n-1$, this fiber has dimension at most $n-2$ provided that the polar quadric $\partial_qF$ does not vanish identically on $S_x$.

Suppose otherwise. The ideal of $S_x$ in $T_xX$ is generated by the irreducible cubic $F|_{T_xX}$; since $\partial_qF$ is quadratic, its restriction $(\partial_qF)|_{T_x X}$ must be zero. Therefore $dF_x(q)=(\partial_q F)|_{T_xX}(x)=0$ and then $q\in T_xX$. As a consequence, the differentiation along $q\in T_xX$ commutes with restriction to $T_xX$. Hence
\[
 (\partial_q F)|_{T_xX} = \partial_q(F|_{T_xX}).
\]
Setting $G=F|_{T_xX}$, we have $\partial_{q}G=0$. As $S_x$ is defined by $G$ in $T_xX$, the vanishing identity $\partial_{q}G=0$ shows that $S_x$ is a cone with vertex $q$. 

If $q=x$, this contradicts $x\in X^\circ$. We discuss the case $q\ne x$. The vanishing identity $\partial_{q}G=0$ also implies $\partial_q (dG)=0$. Recall that $y\in S_x$ belongs to $\mathrm{Sing}(S_x)$ if and only if $dG_y=0$. Now $x\in\operatorname{Sing}(S_x)$ and $\partial_q (dG)=0$ give
\[
 dG_{\lambda\widehat x+\mu\widehat q}
 =\lambda^2dG_{\widehat x}=0.
\]
Thus every point of the line $\langle q,x \rangle$ is singular on $S_x$, contrary to its finite singular locus in Lemma~\ref{cubic-tangent-sections}. This proves the required bound on the fibers of $p_W$. Consequently
\[
 \dim\mathscr B_W\le\dim\mathscr I_W\le\dim W+2(n-2)\le3n-6.
\]

\smallskip\noindent\textbf{Step 4: Conclusion.}
Summarizing the estimates above, we have
\[
\dim M_x=3n-5,\qquad \max\{\dim\mathscr B_W, \dim\mathscr B_0,\dim\mathscr B_A\}\le 3n-6.
\]
This proves the inequality in Step 1.
\end{proof}

\subsection{Escaping for anchored curves}

\begin{defn}\label{cubic-incidence}
Write $[C]=(x,y,[\ell],[\Pi])\in M$. The incidence of parameters and source points is the universal line over $M$
\begin{equation}\label{cubic-universal-line}
 \mathcal I=\{([C],t) \mid [C]\in M,\ t\in L_\Pi\subset\mathcal T_y\}.
\end{equation}
Let $I\subset\mathcal I$ be the open
\[
 I=\{([C],t)\in\mathcal I \mid t\in L_\Pi\setminus A_y,\ \rho_y(t)\notin B_x\},
\]
where $t\notin A_y$ ensures that the formula \eqref{cubic-tangent-map} is defined at $t$. The morphisms in \eqref{escape-diagram} are
\[
 \pi:I\to M,\qquad \evz=\Anc\circ\pi:I\to X,\qquad
 \ev:I\to X,\quad ([C],t)\mapsto \tau_x(\rho_y(t)),
\]
where $\pi$ is the projection. For $U=X\setminus Z$, define the escaping locus
\begin{equation}\label{cubic-escaping-locus}
 E=\{([C],t)\in I \mid \ev([C],t)\in U \}.
\end{equation}
\end{defn}

\begin{lem}\label{cubic-escape-fibers}
Suppose $n\ge3$, or $n=2$ and $Z\cap L_X=\varnothing$. The escaping locus has the following properties.
\begin{enumerate}[label=\textup{(E\arabic*)}]
\item $\ev(E)\subset U$.
\item Both $\pi|_E:E\to M$ and $\evz|_E:E\to X$ are smooth.
\item For every scheme point $z\in|Z|$, the fiber
\[
 E_z=E\times_{X,\evz}\Spec\kappa(z)
\]
is nonempty and geometrically integral over $\kappa(z)$.
\end{enumerate}
\end{lem}
\begin{proof}
\noindent\textup{(E1)} This follows from the definition \eqref{cubic-escaping-locus}.

\medskip

\noindent\textup{(E2)} By \eqref{cubic-universal-line}, $\mathcal I\to M$ is a projective line bundle. Since $E$ is open in $\mathcal I$, the restriction $\pi|_E$ is smooth.

Let $D\subset X\times_K X$ be the closed tangent incidence defined by $dF_x(y)=0$, and put
\[
 D^\circ=\{(x,y)\in D \mid y\in X^\circ,\ T_xX\ne T_yX\}.
\]
Applying the construction in the proof of Lemma~\ref{cubic-anchor-fiber} over $D^\circ$ exhibits $M\to D^\circ$ as the composite of two projective bundle projections. Thus the smoothness of $\evz|_E=\Anc\circ(\pi|_E)$ follows from that of the first projection $p_1:D^\circ\to X$.

View $D$ as a closed subscheme of $X\times_K\P(V)\simeq\P_X^{n+1}$ over $X$ via the first projection. For each scheme point $x\in X$, its fiber is $S_x\subset T_xX\simeq\P^n_{\kappa(x)}$. The restriction $F|_{T_xX}$ is nonzero since $X$ is geometrically integral. Twisting the exact sequence
\[
 0\longrightarrow\mathcal O_{T_xX}(-3)\xrightarrow{F|_{T_xX}}\mathcal O_{T_xX}\longrightarrow\mathcal O_{S_x}\longrightarrow 0
\]
by $\mathcal O_{T_xX}(m)$ and taking the long exact sequence in cohomology gives
\[
 P_{S_x}(m)=\binom{m+n}{n}-\binom{m+n-3}{n}.
\]
The ambient $\mathcal O(1)$ restricts to $\mathcal O_{T_xX}(1)$ on the linear hyperplane $T_xX$, so this is also the Hilbert polynomial of $D_x$ in $\P^{n+1}_{\kappa(x)}$. It is independent of $x$, so $D\to X$ is flat by \cite[Theorem~III.9.9]{Hartshorne1977}. Its restriction $p_1$ is therefore flat.

By the Jacobian calculation in the proof of Lemma~\ref{cubic-tangent-sections} applied over $\kappa(x)$, the fiber of $p_1$ over each scheme point $x$ is $S_x^{\sm}\cap (X^\circ)_{\kappa(x)}$, which is smooth over $\kappa(x)$. The fiberwise criterion for smoothness shows that $p_1$ is smooth.

\medskip

\noindent\textup{(E3)} Fix a scheme point $z\in |Z|$. For any $([C],t)\in E_z$, we have $\rho_y(t)\notin S_z$. Indeed, if $\rho_y(t)\in S_z\setminus B_z$, then $\ev([C],t)=z\in Z$, contrary to \eqref{cubic-escaping-locus}.

By Lemma~\ref{cubic-anchor-fiber} applied over $\kappa(z)$, $M_z$ is geometrically integral, using $z\notin L_X$ when $n=2$. The fiber $E_z$ is open in the projective line bundle $\mathcal I_z=\mathcal I\times_M M_z$ over $M_z$. It therefore suffices to show nonemptiness over an algebraic closure of $\kappa(z)$.

Choose $y\in S_z^{\sm}\cap X^\circ$ and $[\ell]\in\mathcal T_y^z$ as in the proof of Lemma~\ref{cubic-anchor-fiber}. We aim to choose $t\in\mathcal T_y\setminus A_y$ with $\rho_y(t)\notin S_z$ and $\tau_z(\rho_y(t))\in U$, which determines $L_\Pi=\langle[\ell],t\rangle$ as $[\ell]\neq t$ ($[\ell]\in A_y\cup\rho_y^{-1}(S_z)$ while $t$ lies outside this union).

Since $T_yX\ne T_zX$ and the integral cubic $S_y$ spans $T_yX$, the open $S_y\setminus S_z$ is nonempty. The involution $\tau_z$ maps it isomorphically onto a locally closed subset of dimension $n-1$, which meets $U$ because $\dim Z\le n-2$. Hence $(\tau_z|_{S_y\setminus S_z})^{-1}(U)$ is a nonempty open subset of $S_y$. By dominance of $\rho_y\colon\mathcal T_y\setminus A_y\to S_y$, choose $t$ whose image lies in this open subset. This proves that $E_z$ is nonempty and geometrically integral.
\end{proof}

\subsection{Arithmetic purity}

\begin{prop}\label{cubic-local-lifting}
Let $k=K$ be a number field and suppose $n\ge3$, or $n=2$ and $Z\cap L_X=\varnothing$. Fix the model $\U$ and the finite set $S_{\mathrm{esc}}$ from the escaping lemma~\ref{escape}. For every $x\in (U\cap X^\circ)(k)$ and every finite set $S$ of finite places outside $S_{\mathrm{esc}}$ there exists a pointed morphism
\[
 f:(\P^1_k,a)\longrightarrow(U,x)
\]
such that $f(b_v)\in\U(\O_v)$ for some $b_v\in\P^1(k_v)$ at every $v\in S$.
\end{prop}
\begin{proof}
Lemma~\ref{cubic-escape-fibers} verifies the hypotheses of the escaping lemma~\ref{escape}. When $x\notin \U(\O_v)$, the escaping lemma~\ref{escape} supplies a nonempty $v$-adic open subset $L_{v,x}\subset M_x(k_v)$ admitting an integral evaluation. By Lemmas~\ref{cubic-anchor-fiber} and~\ref{cubic-avoidance}, $G_x$ is open and dense in the smooth $k$-rational variety $M_x$. Weak approximation on $M_x$ gives one $[C]\in G_x(k)$ in all these open subsets. The required pointed morphism is given by 
\[
f_C: L_\Pi \to U,\qquad [\ell]\mapsto x
\]
as in \eqref{cubic-pointed-map}. At the places $v\in S$ with $x\notin \U(\O_v)$, use the parameter given by the construction of $L_{v,x}$. At places $v\in S$ with $x\in \U(\O_v)$, take $b_v=[\ell]$.
\end{proof}

\begin{lem}\label{cubic-puncture-displacement}
Suppose $n=2$ and $X(k)$ is Zariski dense. For every finite reduced $Z\subset X$, there is a point $c\in X^\circ(k)\setminus Z$ with $S_c\cap Z=\varnothing$ such that $Z_c=\tau_c(Z)$ misses $L_X$. The secant involution restricts to a morphism
\begin{equation}\label{cubic-displacement-map}
 \tau_c:X\setminus(Z_c\cup\{c\})\longrightarrow X\setminus Z
\end{equation}
that is an isomorphism between $X\setminus (S_c\cup Z_c)$ and $X\setminus (S_c\cup Z)$.
\end{lem}
\begin{proof}
For each geometric point $z\in Z$, the condition $z\in T_cX$ is $dF_c(z)=0$, equivalent to $\partial_zF (c)=0$. The polar quadric $\partial_zF$ does not vanish identically on $X$. If it did, it would be the zero polynomial because $X$ is cubic and integral. This would make $X$ a cone, which is impossible. Hence excluding the loci $V(\partial_z F)$ for finitely many $z\in Z$ defines a nonempty open subset $X_1\subset X^\circ \setminus Z$, in which $S_c\cap Z=\varnothing$ holds always.

For $c\notin S_z$ and $z\notin S_c$, we have $\tau_c(z)=\tau_z(c)$ by definition. For $c\in X_1$, we have $z\notin S_c$ for $z\in Z$. Excluding finitely many $S_z$ and $\overline{\tau_z(L_X\setminus S_z)}$ for $z\in Z$ on $X_1$, we obtain a nonempty open subset $X_2\subset X_1$ in which $\tau_c(Z)$ misses $L_X$. Indeed, if $\tau_c(z)=\tau_z(c)\in L_X$, then $c\in \tau_z(L_X\setminus S_z)$, since $\tau_z$ acts on $X\setminus S_z$ as an involution.

As $X(k)$ is Zariski dense, we choose $c\in X_2(k)$. The secant involution $\tau_c:X\dashrightarrow X$ is regular away from $c$ as $c\in X^\circ$ and defines an involution on $X\setminus S_c$, which contains $Z$. This gives \eqref{cubic-displacement-map}.
\end{proof}

\begin{thm}\label{cubic-purity}
Let $X/k$ be a smooth cubic hypersurface of dimension $n\ge2$ over a number field. If $X$ satisfies $\WA$--BM, then for every closed $Z\subset X$ of codimension at least two, $U=X\setminus Z$ satisfies
\[
 \ol{U(k)}^{\,U(\A_k)}=U(\A_k)^{\Br(U)} .
\]
\end{thm}
\begin{proof}
Give $Z$ the reduced structure. By Lemma~\ref{wa-bm-open}, $U$ satisfies $\WA$--BM. If $n\ge3$, or if $n=2$ and $Z$ misses $L_X$, Proposition~\ref{cubic-local-lifting} verifies the hypothesis of the anchoring lemma~\ref{anchor} with $V=U\cap X^\circ$, so $U$ satisfies $\SA$--BM.

It remains to treat the case that $L_X$ meets $Z$ on a cubic surface. We may assume $X(k)$ is Zariski dense by the assumption of $\WA$--BM and Lemma~\ref{wa-bm-open}. Apply Lemma~\ref{cubic-puncture-displacement} and put $U'=X\setminus(Z_c\cup\{c\})$. Spread out the morphism $\tau_c$ of \eqref{cubic-displacement-map} between the chosen models after enlarging the finite set of places. Let $V=\tau_c(X^\circ \setminus (S_c\cup Z_c))$ be open and dense in $U$ with $\tau_c(V)=X^\circ \setminus (S_c\cup Z_c)$. Let $x\in V(k)$ and $x'=\tau_c(x)$. The puncture $Z_c\cup \{c\}$ of $U'$ misses $L_X$. Apply Proposition~\ref{cubic-local-lifting} to $x'$ and the given finite set $S$, obtaining $f':(\P^1_k,a)\to(U',x')$. The composition $\tau_c\circ f'$ passes through $x$ and has an integral value at each $v\in S$, since $\tau_c:\U'\to \U$ is defined over $\O_v$. This verifies the hypotheses of the anchoring lemma~\ref{anchor} on $V\subset U$ when $n=2$ and $L_X$ meets $Z$. Thus $U$ satisfies $\SA$--BM.
\end{proof}

%% file: 06_degree_two_del_pezzo_surfaces.tex
\section{Degree-Two del Pezzo Surfaces}\label{dp2}

Let $X/k$ be a degree-two del Pezzo surface over a number field. Following Demeio, Streeter, and Winter \cite{DemeioStreeterWinter2024}, we use rational seed curves and the involution $q\mapsto\phi(p,q)$. Given a finite closed subset $Z\subset X$, we fix one such seed curve $C_{p_0}$ with normalization $c:\P^1_k\to C_{p_0}$. For a fixed general rational anchor $x$ outside $Z$, varying $a$ gives the curves $t\mapsto\phi(c(t),\phi(c(a),x))$, which send $a$ to $x$ by the involution property. We show that a general member of this family avoids $Z$ and verify the geometric hypotheses of the escaping lemma~\ref{escape}. The anchoring lemma~\ref{anchor} then yields arithmetic purity with Brauer--Manin obstruction. 

By blow-up descent, we also deduce the result for del Pezzo surfaces of degree at least two from the degree-two case.

\paragraph{Notation.}
Let $K$ be a field of characteristic zero and let $X$ be a del Pezzo surface of degree two over $K$. Write $\kappa:X\to\P^2_K$ for the anticanonical double cover, $\iota$ for its deck involution, and $B\subset\P^2_K$ for its smooth branch quartic. Let $X^\circ$ be the complement of the ramification divisor and the $56$ geometric exceptional curves on $X$. For a nonempty finite reduced closed subscheme $Z\subset X$, put $U=X\setminus Z$.

\subsection{Rational curves and the involution}

For $p\in X^\circ(K)$, following \cite[Definition~3.11,Note 3.13]{DemeioStreeterWinter2024} (which is based on \cite[Theorem~3.1]{SalgadoTestaVarillyAlvarado2014}), define
\[
 C_p \in\lvert-2K_X-3p\rvert,
\]
the unique curve in the linear system $\lvert -2K_X\rvert$ containing the point $p$ with multiplicity $3$. The curve $C_p$ is geometrically integral and $K$-rational with its only singularity at $p$. Hence, it has normalization $c:\P^1_K\to C_p$.

For $\kappa(p)\ne\kappa(q)$, write $\ell_{p,q}=\langle\kappa(p),\kappa(q)\rangle$ and $E_{p,q}=\kappa^{-1}(\ell_{p,q})$. Following \cite[Proposition~3.19]{DemeioStreeterWinter2024}, put
\[
 U_\phi=\left\{(p,q)\in X\times X\;\middle|\;
 \begin{array}{@{}l@{}}
  \kappa(p)\ne\kappa(q),\\
  \ell_{p,q}\text{ is not bitangent to }B,\\
  p,q\text{ are smooth points of }E_{p,q}
 \end{array}
 \right\}.
\]
On this open the point procedure is given by the morphism
\[
 \phi:U_\phi\longrightarrow X,\qquad
 (p,q)\longmapsto r,\qquad (r)\sim 2(\iota(p))-(q)\ \text{on }E_{p,q},
\]
where $r$ is the unique smooth point with the indicated divisor class. On the open
\[
 U_{\mathrm{inv}}=\{(p,q)\in U_\phi \mid p\in X^\circ,\ q\notin C_p\}
\]
the morphism
\begin{equation}\label{dp2-involution}
\pr_1\times \phi: U_{\mathrm{inv}}\longrightarrow U_{\mathrm{inv}},\qquad (p,q)\mapsto(p,\phi(p,q))
\end{equation}
is an involution by \cite[Lemma~4.11]{DemeioStreeterWinter2024}.

\begin{lem}\label{dp2-seed}
There is a dense open subset $X_0\subset X^\circ$ defined over $K$ with the following property. For $p_0\in X_0(K)$, let $c:\P^1_K\to C_{p_0}$ be the normalization. For every $z\in Z(\overline{K})$, the locus
\[
 D_z=\{a\in\P^1_{\overline{K}}\mid (c(a),z)\in U_{\mathrm{inv}}\}
\]
is open and dense in $\P^1_{\overline{K}}$, and $a\mapsto\phi(c(a),z)$ is nonconstant on $D_z$.
\end{lem}
\begin{proof}
The proof of \cite[Lemma~4.16]{DemeioStreeterWinter2024} deduces from Proposition~3.27 of that paper that, for any $z\in X(\overline{K})$, the rational map
\[
 \phi^z:X_{\overline{K}}\dashrightarrow X_{\overline{K}},\qquad p\longmapsto\phi(p,z)
\]
is dominant. It is therefore generically finite, since source and target are surfaces.

Fix $z\in Z(\overline{K})$. The locus
\[
U_{\mathrm{inv}}^z=\{p\in X_{\overline{K}} \mid (p,z)\in U_{\mathrm{inv},\overline{K}} \}
\]
is open and dense in $X_{\overline{K}}$ by \cite[Lemma~4.14]{DemeioStreeterWinter2024}. Let $W_z$ be the quasi-finite locus of $\phi^z|_{U_{\mathrm{inv}}^z}$. Each $W_z$ is open and dense by \cite{Stacks01TI} and generic finiteness of $\phi^z$, and the intersection
\[
 X_{0,\overline{K}}=X^\circ_{\overline{K}}\cap \bigcap_{z\in Z(\overline{K})}W_z
\]
descends to a dense open subset $X_0\subset X^\circ$ by Galois invariance. For $p_0\in X_0(K)$, the curve $C_{p_0}$ meets every $W_z$ at $p_0$ by definition. Thus $c^{-1}(W_z)=c^{-1}(W_z\cap C_{p_0})$ is a nonempty open subset of $D_z$. The map $a\mapsto\phi(c(a),z)$ has one-dimensional image on $c^{-1}(W_z)$ by quasi-finiteness of $\phi^z|_{W_z}$.
\end{proof}

\subsection{Anchored curves}

Fix $p_0\in X_0(K)$ and the normalization $c:\P^1_K\to C_{p_0}$ where $X_0$ is defined in Lemma~\ref{dp2-seed}. Define
\[
\Phi: \P^1_K\times X \dashrightarrow X,\qquad (t,q)\mapsto \phi(c(t),q)
\]
and let $D_{\Phi}\subset\P^1_K\times X$ be the maximal domain of the rational map $\Phi$. For any open subset $A\subset X$, write $\Phi^{-1}(A)=(\Phi|_{D_\Phi})^{-1}(A)\subset D_\Phi$.

\begin{defn}
Define the family of anchored curves equipped with the natural projection
\[
 M=\{(x,a)\in X\times\P^1_K \mid (c(a),x)\in U_{\mathrm{inv}}\},
 \qquad \Anc:M\longrightarrow X.
\]
The space $M$ is open dense in $X\times\P^1$ since it is nonempty by Lemma \ref{dp2-seed}.
\medskip

For $[C]=(x,a)\in M$, put $q_{x,a}=\phi(c(a),x)$. The rational map corresponding to $[C]$ is
\begin{equation}\label{dp2-pointed-map}
 f_{x,a}:\P^1_K\dashrightarrow X, \qquad t\mapsto\Phi(t,q_{x,a}),
\end{equation}
which is defined at $a$ with $f_{x,a}(a)=x$ since the map $(x,a)\mapsto(q_{x,a},a)$ is an involution of $M$ by \eqref{dp2-involution}.
\end{defn}

\begin{lem}\label{dp2-avoidance}
There is a dense open subset $V\subset U$ such that, for every $x\in V$, the locus
\[
 G_x=\{(x,a)\in M_x\mid \P^1\times\{q_{x,a}\}\subset\Phi^{-1}(U)\}
\]
is open and dense in $M_x$. For each $(x,a)\in G_x$, the rational map \eqref{dp2-pointed-map} is a morphism to $U$ through $x$, with marked point $a$.
\end{lem}
\begin{proof}
Consider the following open loci of $X$ and $M$, respectively
 \[
 W=\{q\in X \mid \P^1\times\{q\}\subset\Phi^{-1}(U) \},\qquad G=\{(x,a)\in M\mid q_{x,a}\in W\}.
 \]
We claim that
\begin{equation}\label{dp2-avoidance-nonempty}
    W \neq \varnothing.
\end{equation}
By the definition of $W$ and $G$, the fiber of $\Anc|_G: G\to X$ over $x\in X$ is precisely $G_x$. Recall that $(x,a)\mapsto (q_{x,a},a)$ defines an involution on $M$, which is open in $X\times \P^1$. So $G$ is the inverse image of $(W\times\P^1_K)\cap M$ under this involution. By the claim \eqref{dp2-avoidance-nonempty}, $W$ is a nonempty open subset of $X$, hence dense. This implies that $G$ is open and dense in $M$.

The projection $\Anc:M\to X$ is smooth, so $V=\Anc(G)$ is open and dense in $X$. It lies in $U$ because $x=\Phi(a,q_{x,a})$ by \eqref{dp2-pointed-map} and the definition of $G$. For $x\in V$, the fiber $G_x$ is a nonempty open subset of $M_x$, itself open in a projective line, hence dense. This reduces the proof of the lemma to the claim.
\bigskip

Now we return to prove the claim \eqref{dp2-avoidance-nonempty} that $W$ is nonempty. Since $\P^1_K\times X$ is smooth and $X$ is proper, the valuative criterion of properness extends $\Phi$ at every codimension-one point. The complement of $D_{\Phi}$ thus has dimension at most one. Its projection $\pr_X((\P^1\times X) \setminus D_{\Phi})$ is closed by properness of $\P^1_K$. We obtain a dense open subset
\[
W_0= X\setminus \pr_X((\P^1\times X) \setminus D_{\Phi})\subset X
\]
on which $\Phi$ is defined for every $t$.

Work over $\overline{K}$. For $z\in Z(\overline{K})$ consider the closed incidence with the natural projection
\[
 \mathscr I_z=\{(t,q)\in\P^1\times W_0 \mid \Phi(t,q)=z\},\qquad \pi_z:\mathscr I_z \to \P^1.
\]
By definition, we have the following containment
\begin{equation}\label{dp2-avoidance-containment}
 W_0\setminus \bigcup_{z\in Z(\overline{K})} \pr_{W_0}(\mathscr I_z) \subset W.
\end{equation}
For each $t\in \P^1$, consider the rational map
\[
\Phi_t=\phi(c(t),\cdot): X \dashrightarrow X
\]
which is an involution on a dense open subset of $X$ by \cite[Remark 3.28]{DemeioStreeterWinter2024}. By definition, we have $\Phi(t,q)=\Phi_t(q)$ for all $q\in W_0$. For each $t\in \P^1$, the fiber $\pi_z^{-1}(t)\subset \Phi_t^{-1}(z)$ is of dimension at most $1$, since $\Phi_t$ is dominant.

The locus $D_z\subset \P^1$ where $(c(t),z)\in U_{\mathrm{inv}}$ is open and dense by Lemma~\ref{dp2-seed}. For $t\in D_z$, the equality $\Phi(t,q)=z$ means $\Phi_t(q)=z$. As $\Phi_t$ is an involution, we have $\Phi_t^2=\operatorname{id}_X$ on the whole domain of $\Phi_t^2$ as $X$ is separated. Now $(c(t),z)\in U_{\mathrm{inv}}$ means $\Phi_t^2$ is well-defined at $q$, and we recover $q=\Phi_t(z)$ from $z$. Hence, for each $t\in D_z$, the fiber $\pi_z^{-1}(t)$ is empty or a single point.

Combining cases for $t$ inside or outside $D_z$, we obtain that $\dim \mathscr I_z\leq 1$. This implies the claim \eqref{dp2-avoidance-nonempty} that $W$ is nonempty by \eqref{dp2-avoidance-containment}.
\end{proof}

\subsection{Escaping for anchored curves}

Let $\mathcal I=M\times\P^1_K$ be the trivial projective line bundle over $M$. We take the open incidence
\[
 I=\{([C],t)\in\mathcal I\mid (t,q_{x,a})\in D_{\Phi}\},
 \qquad [C]=(x,a).
\]
The morphisms in the escaping lemma~\ref{escape} are
\[
 \pi:I\to M,\qquad \evz=\Anc\circ\pi:I\to X,\qquad
 \ev:I\to X,\quad ([C],t)\mapsto f_{x,a}(t),
\]
where $\pi$ is the projection. Define the escaping locus
\[
 E=\{([C],t)\in I\mid \ev([C],t)\in U\}.
\]

\begin{lem}\label{dp2-escape-fibers}
The escaping locus $E$ has the following properties.
\begin{enumerate}[label=\textup{(E\arabic*)}]
\item $\ev(E)\subset U$.
\item Both $\pi|_E:E\to M$ and $\evz|_E:E\to X$ are smooth.
\item For every scheme point $z\in |Z|$, the fiber
\[
 E_z=E\times_{X,\evz}\Spec\kappa(z)
\]
is nonempty and geometrically integral of dimension two.
\end{enumerate}
\end{lem}
\begin{proof}
We have $\ev(E)\subset U$ by definition. The maps $\pi$ and $\Anc$ are restrictions of projections from products with $\P^1_K$, hence are smooth. The fiber $E_z$ is open in $\P^1_{\kappa(z)}\times\P^1_{\kappa(z)}$, so it suffices to show that it is nonempty.

Work over an algebraic closure of that field. A point of $E_z$ is a pair $(a,t)\in \P^1\times \P^1$ with $f_{z,a}(t)\in U$. By Lemma~\ref{dp2-seed}, the closed locus
\[
A_z= \overline{\{q_{z,a}=\phi(c(a),z) \mid a\in M_z\}}
\]
is an irreducible curve on $X$. By \cite[Proposition~3.30]{DemeioStreeterWinter2024}, the restriction of $\phi$ to $C_{p_0}\times A_z$ is dominant. Consequently the following rational map
\[
 \P^1\times \P^1 \dashrightarrow C_{p_0}\times A_z \dashrightarrow X,\qquad (a,t)\mapsto (c(t),q_{z,a})\mapsto \phi(c(t),q_{z,a})
\]
is dominant. Lifting a point from $X\setminus Z$ along this dominant map gives a point of $E_z$.
\end{proof}

\subsection{Arithmetic purity}

\begin{thm}\label{dp2-purity}
Let $X$ be a del Pezzo surface of degree two over a number field $k$ satisfying $\WA$--BM. For every finite closed subset $Z\subset X$ and $U=X\setminus Z$,
\[
 \ol{U(k)}^{\,U(\A_k)}=U(\A_k)^{\Br(U)}.
\]
\end{thm}
\begin{proof}
Give $Z$ the reduced structure. We can assume $U(\A_k)^{\Br(U)}\neq \varnothing$, since otherwise $U(k)=\varnothing$. Since $X$ satisfies $\WA$--BM, $U$ satisfies $\WA$--BM and has Zariski dense rational points by Lemma~\ref{wa-bm-open}. So we fix a point $p_0\in X_0(k)$ and the normalization $c:\P^1_k\to C_{p_0}$ as in Lemma \ref{dp2-seed}.

Apply the escaping lemma~\ref{escape} to $E\subset I$ using Lemma~\ref{dp2-escape-fibers}. Fix the resulting models $\XX,\ZZ,\U$ outside the finite set $S_{\mathrm{esc}}$. Let $x\in V(k)$, with $V$ as in Lemma~\ref{dp2-avoidance}, and let $S$ be a finite set of finite places outside $S_{\mathrm{esc}}$. At each $v\in S$ where $x\notin\U(\O_v)$, the escaping lemma supplies a nonempty $v$-adic open subset $L_{v,x}\subset M_x(k_v)$ of parameters admitting an evaluation in $\U(\O_v)$.

The Zariski-open subset $G_x\subset M_x\subset\P^1_k$ is dense, so $G_x(k_v)$ meets each $L_{v,x}$. Weak approximation on $\P^1_k$ gives a single $a\in G_x(k)$ in all these open subsets. The curve $f_{x,a}$ admits integral evaluations for places $v\in S$ with $x\notin \U(\O_v)$ by the construction of $L_{v,x}$ and for places $v\in S$ with $x\in \U(\O_v)$ by taking the marked point $a$. This verifies the hypothesis of the anchoring lemma~\ref{anchor} on $V$ and proves $\SA$--BM for $U$.
\end{proof}

The following theorem is a direct consequence of Theorem~\ref{dp2-purity} and Lemma~\ref{blow-up-descent}.

\begin{thm}\label{del-pezzo-purity}
Let $X$ be a del Pezzo surface of degree at least two over a number field $k$ satisfying $\WA$--BM. For every finite closed subset $Z\subset X$ and $U=X\setminus Z$,
\[
 \ol{U(k)}^{\,U(\A_k)}=U(\A_k)^{\Br(U)}.
\]
\end{thm}
\begin{proof}
We induct on the degree $d$ of $X$, with Theorem~\ref{dp2-purity} as the base case. For $d\ge 3$, let $X^\circ\subset X$ be the complement of the geometric $(-1)$-curves. For every $p\in X^\circ(k)$, the blow-up $Y=\Bl_p X$ is a del Pezzo surface of degree $d-1$ \cite[Remark~2.12]{SalgadoTestaVarillyAlvarado2014}.

Since $X$ is geometrically rational, the quotient $\Br(X)/\Br_0(X)$ is finite \cite[14.1.(6)]{ColliotSkorobogatov2021}. By Lemma~\ref{blow-up-descent}(ii), $Y$ satisfies $\WA$--BM, so it satisfies $\APSA_{\mathrm{BM}}$ by induction. Lemma~\ref{blow-up-descent}(ii) now gives $\APSA_{\mathrm{BM}}$ on $X$.
\end{proof}